\documentclass[hidelinks,onefignum,onetabnum]{siamart251216}

\usepackage{lipsum}
\usepackage{amsfonts}
\usepackage{graphicx}
\usepackage{epstopdf}
\usepackage{tikz}
\usepackage{algorithmic}
\ifpdf
  \DeclareGraphicsExtensions{.eps,.pdf,.png,.jpg}
\else
  \DeclareGraphicsExtensions{.eps}
\fi

\newsiamremark{remark}{Remark}
\newsiamremark{hypothesis}{Hypothesis}
\crefname{hypothesis}{Hypothesis}{Hypotheses}
\newsiamthm{claim}{Claim}
\newsiamremark{fact}{Fact}
\crefname{fact}{Fact}{Facts}

\headers{POD-HOMS method for Thermo-Viscoelastic  problems}{GEHAO WANG and HAO DONG}

\title{A POD-Accelerated High-Order Multiscale Method and Error Analysis for  Nonlocal-in-Time Thermo-Viscoelastic Coupled Problems of Composite Materials \thanks{Submitted to the editors DATE.
\funding{This work was supported by the National Natural Science Foundation of China (No.\hspace{1mm}12471387), Natural Science Basic Research Program of Shaanxi (No.\hspace{1mm}2026JC-YXQN-017), Xidian University Specially Funded Project for Interdisciplinary Exploration (No.\hspace{1mm}TZJH2024008), Fundamental Research Funds for the Central Universities (No.\hspace{1mm}QTZX25082), and Innovation Capability Support Program of Shaanxi Province (No.\hspace{1mm}2024RS-CXTD-88).}}}

\author{Gehao Wang\thanks{School of Mathematics and Statistics, Xidian University, Xi'an, 710071 China.}
	\and Hao Dong\thanks{Corresponding author. School of Mathematics and Statistics, Xidian University, Xi'an, 710071 China (\email{donghao@mail.nwpu.edu.cn}).}}

\usepackage{amsopn}

\usetikzlibrary{arrows.meta}

\ifpdf
\hypersetup{
	pdftitle={A POD-Accelerated High-Order Multiscale Method and Error Analysis for  Nonlocal-in-Time Thermo-Viscoelastic Coupled Problems of Composite Materials},
	pdfauthor={GEHAO WANG, HAO DONG}
}
\fi

\begin{document}
	
	\maketitle
	
\begin{abstract}
	With spatially varying relaxation times precluding decoupled time-domain asymptotic analysis and right-half-plane frequency evaluation incurring prohibitive computational cost, multiscale simulation of nonlocal-in-time, two-way coupled thermo-viscoelastic problems in composite materials is challenging. This study proposes a high-order multiscale method accelerated by two-level proper orthogonal decomposition (POD-HOMS), whose main contributions lie in a well-posed, frequency-decoupled HOMS formulation, rigorous asymptotic and fully discrete error analyses, and an error-certified parallel reduced-order solver. Specifically, Laplace transformation eliminates fractional hereditary convolutions, while inversion along hyperbolic contours entering the left half-plane achieves rapid quadrature convergence with uniform well-posedness. On these contours, multiscale asymptotic expansion yields a parallelizable HOMS model preserving local momentum and heat balance, accompanied by an explicit-rate global error estimate for the time-domain HOMS solution. Furthermore, a parallel two-level algorithm over multi-window graded contours accelerates multi-frequency solves by pairing exact-affine POD for unit cell problems with adaptive block POD for the homogenized system under a unified fully discrete error bound. Three-dimensional numerical experiments including a real-world composite cold-plate confirm that the  POD-HOMS method substantially reduces runtime and peak memory with high microscale accuracy beyond full-resolution direct numerical simulation (DNS) limits, offering an efficient, error-controlled tool for large-scale thermo-viscoelastic composite simulations.
\end{abstract}
	
	
	
	\section{Introduction}\label{sec:introduction}
	Periodic composite materials are widely deployed in aerospace thermal protection structures, actively cooled microchannel cold-plates for high-power electronics, and automotive vibration-isolation components owing to their low mass density, high specific stiffness, tunable thermal conductivity, and viscoelastic damping \cite{ref:Kim2026TPS,ref:Li2026ColdPlate,ref:Porter2026Damping}.  Under severe dynamic service conditions involving localized hotspot heat fluxes on the order of $10^5$ to $10^6\ \mathrm{W/m}^2$, pulsed thermal shock, or high-frequency mechanical excitation, constituent stiffness and thermal conductivity contrasts spanning two to three orders of magnitude induce steep microscale field oscillations \cite{ref:16,ref:23}, while strong bidirectional thermo-mechanical coupling and history-dependent viscoelastic dissipation act concurrently \cite{ref:17,FrancfortSuquet1986}. Because the characteristic size of the periodic unit cell (PUC) is orders of magnitude smaller than the macroscopic structural dimensions, full-resolution DNS requires exceptionally refined spatial meshes and heavy hereditary history storage, incurring prohibitive computational cost and memory demands. Therefore, developing accurate and computationally efficient multiscale methods for nonlocal-in-time thermo-viscoelastic coupled  problems carries great theoretical significance and practical value for performance prediction and structural design of composite materials.
	
	Within the continuum mechanics framework, we first formulate the governing mathematical model. Recall the Caputo fractional derivative of order $\alpha\in(0,1)$ \cite{ref:Diethelm2010}:
	\(\displaystyle {}^C\!D_t^\alpha y(t)
	= \frac{1}{\Gamma(1-\alpha)}
	\int_0^t (t-s)^{-\alpha} \frac{\partial y}{\partial s}(s)\,ds,\)
	where $\Gamma(\cdot)$ denotes the Gamma function. On a bounded convex domain $\Omega\subset\mathbb{R}^3$ with Lipschitz boundary $\partial\Omega = \partial\Omega_u \cup \partial\Omega_\sigma = \partial\Omega_T \cup \partial\Omega_q$ ($\partial\Omega_u\cap\partial\Omega_\sigma=\emptyset$, $\partial\Omega_T\cap\partial\Omega_q=\emptyset$, $\mathrm{meas}(\partial\Omega_u)>0$, $\mathrm{meas}(\partial\Omega_T)>0$), momentum balance, energy conservation, Fourier's law, and the fractional Kelvin--Voigt viscoelastic law \cite{ref:33,ref:31} yield the coupled multiscale initial--boundary value problem on $(0,T)$:
	\begin{equation}\label{1}
		\left\{
		\begin{aligned}
			&\rho^\varepsilon(\boldsymbol{x})\frac{\partial^2 u_i^\varepsilon(\boldsymbol{x},t)}{\partial t^2}
			-\frac{\partial\sigma_{ij}^\varepsilon(\boldsymbol{x},t)}{\partial x_j}
			= f_i(\boldsymbol{x},t) \quad \text{in }\Omega\times(0,T),\\[2pt]
			&\sigma_{ij}^\varepsilon(\boldsymbol{x},t)
			= C_{ijkl}^\varepsilon(\boldsymbol{x})\Bigl[
			\frac{\partial u_k^\varepsilon(\boldsymbol{x},t)}{\partial x_l}
			+ \bigl(\tau^\varepsilon(\boldsymbol{x})\bigr)^{\alpha^\varepsilon(\boldsymbol{x})}\,{}^C\!D_t^{\alpha^\varepsilon(\boldsymbol{x})}\frac{\partial u_k^\varepsilon(\boldsymbol{x},t)}{\partial x_l}
			\Bigr] \\
			&\qquad\qquad - B_{ij}^\varepsilon(\boldsymbol{x})\bigl(T^\varepsilon(\boldsymbol{x},t)-T_{\mathrm{ref}}\bigr) \quad \text{in }\Omega\times(0,T),\\[2pt]
			&\rho^\varepsilon(\boldsymbol{x})c^\varepsilon(\boldsymbol{x})\frac{\partial T^\varepsilon(\boldsymbol{x},t)}{\partial t}
			-\frac{\partial}{\partial x_i}\!\left(K_{ij}^\varepsilon(\boldsymbol{x})\frac{\partial T^\varepsilon(\boldsymbol{x},t)}{\partial x_j}\right) \\
			&\qquad\qquad + T_{\mathrm{ref}}B_{ij}^\varepsilon(\boldsymbol{x})\frac{\partial^2 u_i^\varepsilon(\boldsymbol{x},t)}{\partial t\,\partial x_j}
			= r(\boldsymbol{x},t) \quad \text{in }\Omega\times(0,T),\\[2pt]
			&u_i^\varepsilon(\boldsymbol{x},t) = \bar{u}_i(t) \quad \text{on }\partial\Omega_u\times(0,T), \quad T^\varepsilon(\boldsymbol{x},t) = T_{\mathrm{ref}} \quad \text{on }\partial\Omega_T\times(0,T),\\[2pt]
			&\sigma_{ij}^\varepsilon(\boldsymbol{x},t)n_j = \bar{d}_i(\boldsymbol{x},t) \quad \text{on }\partial\Omega_\sigma\times(0,T),\\[2pt]
			&K_{ij}^\varepsilon(\boldsymbol{x})\frac{\partial T^\varepsilon(\boldsymbol{x},t)}{\partial x_j}n_i = \bar{q}(\boldsymbol{x},t) \quad \text{on }\partial\Omega_q\times(0,T),\\[2pt]
			&u_i^\varepsilon(\boldsymbol{x},0) = \phi_i, \quad \frac{\partial u_i^\varepsilon(\boldsymbol{x},0)}{\partial t} = \psi_i(\boldsymbol{x}), \quad T^\varepsilon(\boldsymbol{x},0) = T_{\mathrm{ref}} \quad \text{in }\Omega.
		\end{aligned}
		\right.
	\end{equation}
Here $T>0$ is the final time, $\varepsilon>0$ is the characteristic size of the PUC, and the unknowns are the displacement $\boldsymbol{u}^\varepsilon(\boldsymbol{x},t)=(u_1^\varepsilon,u_2^\varepsilon,u_3^\varepsilon)^\top$ and temperature $T^\varepsilon(\boldsymbol{x},t)$. The Cauchy stress $\sigma_{ij}^\varepsilon$ combines linear elasticity, time-fractional viscous memory with relaxation time $\tau^\varepsilon(\boldsymbol{x})>0$, fractional order $\alpha^\varepsilon(\boldsymbol{x})\in(0,1)$, and thermal expansion. The coefficients $\rho^\varepsilon$, $c^\varepsilon$, $\{C_{ijkl}^\varepsilon\}$, $\{B_{ij}^\varepsilon\}$, and $\{K_{ij}^\varepsilon\}$ denote the mass density, specific heat, elastic tensor, thermal modulus, and thermal conductivity, respectively. Moreover, $T_{\mathrm{ref}}$ is the reference temperature, $f_i$ and $r$ are the body force and heat source, $\bar{u}_i(t)$ is the prescribed displacement on $\partial\Omega_u$, $\bar{d}_i$ and $\bar{q}$ are the prescribed traction on $\partial\Omega_\sigma$ and heat flux on $\partial\Omega_q$, $\boldsymbol{n}=(n_1,n_2,n_3)^\top$ is the outward unit normal, $\phi_i\in\mathbb{R}$ is the constant initial displacement, and $\psi_i(\boldsymbol{x})$ is the initial velocity.
	
Experimental and theoretical studies have demonstrated that time-fractional constitutive models accurately capture power-law stress relaxation and creep in polymers and composite materials with few parameters \cite{ref:44}. In particular, Bazarra et al.~\cite{ref:4} and Cao~\cite{ref:Cao2026DampedWave} established a priori finite element error estimates, well-posedness, and stability for poro-thermo-viscoelastic and time-fractional damped wave systems. However, these investigations assumed spatially uniform or macroscopically equivalent coefficients. For the heterogeneous coupled system \eqref{1} with $0<\varepsilon\ll 1$, sharply discontinuous constituent properties generate severe microscale oscillations that homogeneous models cannot resolve.
	
Over the past decades, numerous multiscale methods have been developed to handle spatial heterogeneity, including the multiscale finite element method (MsFEM) \cite{ref:9}, the heterogeneous multiscale method (HMM) \cite{ref:10}, localized orthogonal decomposition (LOD) \cite{ref:11}, $\mathrm{FE}^2$ \cite{ref:12}, and the multicontinuum homogenization method \cite{ref:Xie2026HighContrast}. For viscoelastic and thermoviscoelastic composite materials, Xu et al.~\cite{ref:22} developed non-conforming coupling RI-IGABEM for multiscale thermoelastic--viscoelastic problems, and Del Toro et al.~\cite{ref:DelToro2026} formulated dynamic non-local homogenization for periodic thermo-viscoelastic materials.  Nevertheless, these methods typically involve a trade-off between macroscopic computational efficiency and local microscopic accuracy. Under scale separation, the classical asymptotic homogenization method (AHM) \cite{ref:13,SanchezPalencia1980} derives macroscopic homogenized material parameters from unit cell problems, yet its first-order approximation remains insufficient to accurately capture steep microscale oscillatory fields and maintain local physical balance.  In response to these limitations, Cui, Dong, Yang, and co-workers systematically developed HOMS methods incorporating second-order correction terms for curvilinear heat conduction \cite{ref:14}, multi-configuration composite mechanics \cite{ref:15}, dynamic and nonlinear coupled thermo-mechanical composite materials and shells \cite{ref:16,ref:17,ref:18}, aging linear viscoelasticity \cite{ref:19}, and second-order reduced homogenization for nonlinear axisymmetric thermo-mechanical problems \cite{ref:26}. Even so, when the relaxation time $\tau^\varepsilon$ varies across constituent materials, direct time-domain asymptotic expansion couples macroscopic fields, microscopic fluctuations, and hereditary fractional convolutions, producing macro-micro and space-time coupled cell problems that remain highly challenging to handle directly.
	
For the temporal discretization of Caputo fractional derivatives, sequential time-stepping schemes incur substantial computational and memory overhead in long-time three-dimensional coupled simulations with spatially varying fractional orders. Direct discretizations such as graded L1 and averaged L1 schemes \cite{ref:42,ref:Kelly2026Graded} must store and sum the entire solution history at every time step, whereas fast approximations such as sum-of-exponentials and Newmark-diffusive methods \cite{ref:Jiang2017,ref:41} require storing and updating numerous auxiliary history variables across coupled meshes. Transforming \eqref{1} into the Laplace domain naturally decouples hereditary convolutions across frequencies. Notably, Wang et al.~\cite{ref:23} developed a frequency-domain second-order multiscale method with strong convergence for coupled thermoelastic composite materials. However, performing inversion along a vertical line in the right half-plane requires solving full-order unit cell and macroscopic systems at many frequency nodes. Although deforming the inversion path onto hyperbolic contours extending into the left half-plane \cite{ref:LopezPalenciaSchadle2006,ref:LopezLubichSchadle2008} drastically reduces quadrature nodes via super-exponential decay, extending this strategy to heterogeneous fractional thermo-viscoelastic systems remains open.
	
	Even with far fewer quadrature points, evaluating frequency-dependent unit cell problems and coupled macroscopic homogenized equations at every complex node is still computationally expensive. Driven by the need to accelerate repeated parameterized solves, reduced-order modeling techniques have attracted growing attention. In particular, Martin~\cite{ref:Martin2026ROM} developed an efficient reduced-order model for composite homogenization, while Gu et al.~\cite{ref:Gu2026POD} constructed a POD strategy for coupled poroelastic systems. Despite these advances, an error-certified two-level POD framework tailored to complex-valued frequency-domain multiscale thermo-viscoelasticity on left-half-plane contours has not yet been established.
	
	In summary, little research has addressed HOMS modeling, rigorous convergence analysis, and certified model reduction for the nonlocal-in-time coupled system \eqref{1} in periodic composite materials. This gap stems from three primary obstacles: spatially varying relaxation times $\tau^\varepsilon(\boldsymbol{x})$ and fractional orders $\alpha^\varepsilon(\boldsymbol{x})$ hinder time-domain decoupling of unit cell problems, phase mismatches among inertial, thermal, and multi-order fractional operators challenge $\varepsilon$-uniform well-posedness on left-half-plane contours, and repeated multi-frequency solves demand error-controlled  reduction. Extensive engineering demands in thermal protection and microchannel cooling strongly motivate continued research on this challenging problem.

	The remainder of this paper is organized as follows. Section~\ref{sec:multiscale} transforms the time-domain problem \eqref{1} into the Laplace domain to enable decoupled multiscale analysis unattainable in the time domain, establishes uniform frequency-domain well-posedness on hyperbolic contours entering the left half-plane, and formulates the frequency-decoupled HOMS computational model. Section~\ref{sec:error_multiscale} conducts pointwise local residual analysis and derives an explicit-rate global asymptotic error estimate for the time-domain HOMS solution. Section~\ref{sec:numerical_algorithm} presents the parallel two-level POD-HOMS algorithm over multi-window graded hyperbolic contours, and Section~\ref{sec:error_pod_homs} establishes its unified fully discrete error bound.  Section~\ref{sec:numerical_examples} presents several engineering-oriented three-dimensional composite numerical examples, including a large-scale dual-channel composite cold-plate, to verify the accuracy, efficiency, and robustness of the proposed POD-HOMS method. Finally, concluding remarks and future directions are given in Section~\ref{sec:conclusions}, with detailed residual expressions deferred to Appendix~\ref{app:residuals}. Throughout this paper, the Einstein summation convention over repeated indices is adopted, and index-free notation is used as a compact shorthand for the corresponding componentwise tensors and vectors.
	
	\section{Frequency-domain well-posedness and the HOMS computational model}\label{sec:multiscale}
	\subsection{Laplace transform and well-posedness of the transformed multiscale problem}
	Introducing the fast microscopic variable $\boldsymbol{y} = \boldsymbol{x}/\varepsilon = (y_1,y_2,y_3)$ on the PUC $\mathcal{Y} = [0,1]^3$, we express all material coefficients in \eqref{1} as $1$-periodic functions $\rho(\boldsymbol{y}), c(\boldsymbol{y}), C_{ijkl}(\boldsymbol{y}), B_{ij}(\boldsymbol{y}), K_{ij}(\boldsymbol{y}), \tau(\boldsymbol{y}), \alpha(\boldsymbol{y})$ of $\boldsymbol{y}$.
	Define $V_u = \{\boldsymbol{v}\in(H^1(\Omega))^3 : \boldsymbol{v}\vert{}_{\partial\Omega_u}=\mathbf{0}\}$ and $V_\vartheta = \{\eta\in H^1(\Omega) : \eta\vert{}_{\partial\Omega_T}=0\}$. Following \cite{ref:17,ref:18,ref:50}, we impose the following assumptions on \eqref{1}:
	\begingroup
	\renewcommand{\theenumi}{A\arabic{enumi}}
	\renewcommand{\labelenumi}{\textbf{(\theenumi)}}
	\setlength{\leftmargini}{2.7em}
	\begin{enumerate}
		\setlength{\itemsep}{2pt}
		\setlength{\parsep}{0pt}
		\item\label{ass:A1} For a.e. $\boldsymbol{x}\in\Omega$, $C_{ijkl}^\varepsilon=C_{jikl}^\varepsilon=C_{ijlk}^\varepsilon=C_{klij}^\varepsilon$, $K_{ij}^\varepsilon=K_{ji}^\varepsilon$, and $B_{ij}^\varepsilon=B_{ji}^\varepsilon$. Moreover, $\gamma_0\eta_{ij}\eta_{ij}\le C_{ijkl}^\varepsilon(\boldsymbol{x})\eta_{ij}\eta_{kl}\le\gamma_1\eta_{ij}\eta_{ij}$ and $\gamma_0\vert{}\boldsymbol{\zeta}\vert{}^2\le K_{ij}^\varepsilon(\boldsymbol{x})\zeta_i\zeta_j\le\gamma_1\vert{}\boldsymbol{\zeta}\vert{}^2$ for every symmetric matrix $(\eta_{ij})\in\mathbb{R}^{3\times3}$ and vector $\boldsymbol{\zeta}\in\mathbb{R}^3$, with $\gamma_0,\gamma_1>0$ independent of $\varepsilon$.
		\item\label{ass:A2}
		The coefficients $\rho^\varepsilon, c^\varepsilon, C_{ijkl}^\varepsilon, B_{ij}^\varepsilon, K_{ij}^\varepsilon, \tau^\varepsilon, \alpha^\varepsilon$ are real-valued piecewise constant functions uniformly bounded in $L^\infty(\Omega)$ with respect to $\varepsilon$, and $T_{\mathrm{ref}}>0$. For a.e. $\boldsymbol{x}\in\Omega$, $0<\rho^*\le\rho^\varepsilon(\boldsymbol{x})$, $0<c^*\le c^\varepsilon(\boldsymbol{x})$, $0<\tau_*\le\tau^\varepsilon(\boldsymbol{x})$, and $0<\alpha_*\le\alpha^\varepsilon(\boldsymbol{x})\le\alpha^*<1$, where these bounds are independent of $\varepsilon$.
		\item\label{ass:A3}
		$\boldsymbol{f}\in L^2_{\mathrm{loc}}(0,\infty;(L^2(\Omega))^3)$, $r\in L^2_{\mathrm{loc}}(0,\infty;L^2(\Omega))$, $\bar{\boldsymbol{d}}\in L^2_{\mathrm{loc}}(0,\infty;(L^2(\partial\Omega_\sigma))^3)$, $\bar{q}\in L^2_{\mathrm{loc}}(0,\infty;L^2(\partial\Omega_q))$, and $\bar{\boldsymbol{u}}\in H^2_{\mathrm{loc}}([0,\infty);\mathbb{R}^3)$ satisfy, for every $\gamma > 0$, $\displaystyle\int_0^\infty e^{-\gamma t}\bigl(\|\boldsymbol{f}(\cdot,t)\|_{(L^2(\Omega))^3} + \|r(\cdot,t)\|_{L^2(\Omega)} + \|\bar{\boldsymbol{d}}(\cdot,t)\|_{(L^2(\partial\Omega_\sigma))^3} + \|\bar{q}(\cdot,t)\|_{L^2(\partial\Omega_q)} + |\bar{\boldsymbol{u}}(t)| + |\bar{\boldsymbol{u}}''(t)|\bigr)\,dt < \infty$, while $\boldsymbol{\phi}\in\mathbb{R}^3$, $\bar{\boldsymbol{u}}(0)=\boldsymbol{\phi}$, and $\boldsymbol{\psi}\in(L^2(\Omega))^3$.
	\end{enumerate}
	\endgroup
	We introduce the temperature increment $\vartheta^\varepsilon(\boldsymbol{x},t) = T^\varepsilon(\boldsymbol{x},t) - T_{\mathrm{ref}}$ and the linearized strain tensor $\displaystyle e(\boldsymbol{v}) = \frac{1}{2}\bigl(\nabla\boldsymbol{v} + (\nabla\boldsymbol{v})^\top\bigr)$ with $(k,l)$ component $e_{kl}(\boldsymbol{v})$.
	\begin{proposition}\label{prop:time-domain-solution}
		Under \eqref{ass:A1}--\eqref{ass:A3}, the nonlocal-in-time coupled problem \eqref{1} admits a weak solution on $t>0$ whose weak formulation can be Laplace transformed for $\mathrm{Re}\,\lambda>0$.
	\end{proposition}
	Taking the principal branch of $\lambda^{\alpha^\varepsilon(\boldsymbol{x})}$ on $\mathbb{C}\setminus(-\infty,0]$ ($-\pi<\arg\lambda<\pi$), noting that $e(\boldsymbol{\phi})=\mathbf{0}$ since $\boldsymbol{\phi}\in\mathbb{R}^3$ is constant, and applying the Laplace transform to \eqref{1} for $\mathrm{Re}\,\lambda>0$ yields, for $i=1,2,3$ in $\Omega$,
	\begin{equation}\label{2}
		\left\{
		\begin{aligned}
			&\lambda^2 \rho^\varepsilon \widehat{u}_i^\varepsilon
			+ \frac{\partial}{\partial x_j}(B_{ij}^\varepsilon \widehat{\vartheta}^\varepsilon)
			- \frac{\partial}{\partial x_j}\!\left(\widetilde{C}_{ijkl}^\varepsilon(\lambda)\frac{\partial\widehat{u}_k^\varepsilon}{\partial x_l}\right)
			= \widehat{f}_i + \lambda\rho^\varepsilon\phi_i + \rho^\varepsilon\psi_i, \\[2pt]
			&\lambda \rho^\varepsilon c^\varepsilon \widehat{\vartheta}^\varepsilon
			+ \lambda T_{\mathrm{ref}} B_{ij}^\varepsilon \frac{\partial\widehat{u}_i^\varepsilon}{\partial x_j}
			- \frac{\partial}{\partial x_i}\!\left(K_{ij}^\varepsilon \frac{\partial\widehat{\vartheta}^\varepsilon}{\partial x_j}\right)
			= \widehat{r},
		\end{aligned}
		\right.
	\end{equation}	
	subject to $\widehat{\boldsymbol{u}}^\varepsilon = \widehat{\bar{\boldsymbol{u}}}(\lambda)$ on $\partial\Omega_u$, $\widehat{\vartheta}^\varepsilon = 0$ on $\partial\Omega_T$, $(K^\varepsilon\nabla\widehat{\vartheta}^\varepsilon)\cdot\boldsymbol{n} = \widehat{\bar{q}}$ on $\partial\Omega_q$, and $\bigl[\widetilde{C}^\varepsilon(\lambda)e(\widehat{\boldsymbol{u}}^\varepsilon) - B^\varepsilon\widehat{\vartheta}^\varepsilon\bigr]\boldsymbol{n} = \widehat{\bar{\boldsymbol{d}}}$ on $\partial\Omega_\sigma$. Here we define $C_{ijkl}^\tau(\boldsymbol{y}) := \tau(\boldsymbol{y})^{\alpha(\boldsymbol{y})}C_{ijkl}(\boldsymbol{y})$, $\widetilde{C}_{ijkl}(\boldsymbol{y},\lambda) := C_{ijkl}(\boldsymbol{y}) + \lambda^{\alpha(\boldsymbol{y})}C_{ijkl}^{\tau}(\boldsymbol{y})$, and $\widetilde{C}_{ijkl}^\varepsilon(\boldsymbol{x},\lambda) := \widetilde{C}_{ijkl}(\boldsymbol{x}/\varepsilon,\lambda)$. 
	
	Set $V=V_u\times V_\vartheta$ with $\|\boldsymbol z\|_{V_u}=\|e(\boldsymbol z)\|_{L^2}$ and $\|\vartheta\|_{V_\vartheta}=\|\nabla\vartheta\|_{L^2}$, and let $V_u', V_\vartheta'$ be their antilinear duals. For $\boldsymbol{z},\boldsymbol{w}\in V_u$ and $\vartheta,\eta\in V_\vartheta$, define
	\begin{align*}
		m_\varepsilon(\boldsymbol{z},\boldsymbol{w}) &= \int_\Omega \rho^\varepsilon \boldsymbol{z}\cdot\overline{\boldsymbol{w}}\,d\boldsymbol{x},
		& \mathfrak{a}_\varepsilon(\boldsymbol{z},\boldsymbol{w}) &= \int_\Omega C_{ijkl}^\varepsilon e_{kl}(\boldsymbol{z})e_{ij}(\overline{\boldsymbol{w}})\,d\boldsymbol{x}, \\
		\mathfrak{b}_{\varepsilon,\lambda}(\boldsymbol{z},\boldsymbol{w}) &= \int_\Omega \lambda^{\alpha^\varepsilon(\boldsymbol{x})} C_{ijkl}^{\tau,\varepsilon}e_{kl}(\boldsymbol{z})e_{ij}(\overline{\boldsymbol{w}})\,d\boldsymbol{x},
		& s_\varepsilon(\vartheta,\eta) &= \int_\Omega \frac{\rho^\varepsilon c^\varepsilon}{T_{\mathrm{ref}}}\vartheta\overline{\eta}\,d\boldsymbol{x}, \\
		k_\varepsilon(\vartheta,\eta) &= \int_\Omega \frac{K_{ij}^\varepsilon}{T_{\mathrm{ref}}}\frac{\partial\vartheta}{\partial x_j}\frac{\partial\overline{\eta}}{\partial x_i}\,d\boldsymbol{x},
		& d_\varepsilon(\boldsymbol{z},\eta) &= \int_\Omega B_{ij}^\varepsilon e_{ij}(\boldsymbol{z})\overline{\eta}\,d\boldsymbol{x},
	\end{align*}
	where $C_{ijkl}^{\tau,\varepsilon}(\boldsymbol{x}) := C_{ijkl}^\tau(\boldsymbol{x}/\varepsilon)$.
	
	Writing $\widehat{\mathring{\boldsymbol{u}}}^\varepsilon(\boldsymbol{x},\lambda) := \widehat{\boldsymbol{u}}^\varepsilon(\boldsymbol{x},\lambda) - \widehat{\bar{\boldsymbol{u}}}(\lambda) \in V_u$ and noting that $e(\widehat{\bar{\boldsymbol{u}}}(\lambda)) = \mathbf{0}$, we obtain the weak form of \eqref{2}: find $(\boldsymbol z,\vartheta)\in V$ such that, for all $(\boldsymbol w,\eta)\in V$,
	\begin{equation}\label{3}
		\begin{aligned}
			\lambda^2 m_\varepsilon(\boldsymbol z,\boldsymbol w)
			+\mathfrak a_\varepsilon(\boldsymbol z,\boldsymbol w)
			+\mathfrak b_{\varepsilon,\lambda}(\boldsymbol z,\boldsymbol w)
			-\overline{d_\varepsilon(\boldsymbol w,\vartheta)}
			&=F_u(\boldsymbol w),\\
			\lambda s_\varepsilon(\vartheta,\eta)+k_\varepsilon(\vartheta,\eta)
			+\lambda d_\varepsilon(\boldsymbol z,\eta)
			&=F_\vartheta(\eta).
		\end{aligned}
	\end{equation}
	For the lifted solution $(\boldsymbol z,\vartheta)=(\widehat{\mathring{\boldsymbol u}}^\varepsilon,\widehat{\vartheta}^\varepsilon)$ of \eqref{2}, the loads are $\displaystyle F_u(\boldsymbol w)=\int_\Omega\widehat{\boldsymbol f}\cdot\overline{\boldsymbol w}\,d\boldsymbol x + m_\varepsilon(\lambda\boldsymbol\phi+\boldsymbol\psi-\lambda^2\widehat{\bar{\boldsymbol u}}(\lambda),\boldsymbol w) + \int_{\partial\Omega_\sigma}\widehat{\bar{\boldsymbol d}}\cdot\overline{\boldsymbol w}\,ds$ and $\displaystyle F_\vartheta(\eta)=T_{\mathrm{ref}}^{-1}\int_\Omega\widehat r\,\overline\eta\,d\boldsymbol x + T_{\mathrm{ref}}^{-1}\int_{\partial\Omega_q}\widehat{\bar q}\,\overline\eta\,ds$.
	\begin{lemma}\label{lem:right-half-plane}
		Under \eqref{ass:A1}--\eqref{ass:A2}, \eqref{3} has a unique
		solution $(\boldsymbol z,\vartheta)\in V$ for every
		$\mathrm{Re}\,\lambda>0$. For any $\mu,R>0$, if
		$\mathrm{Re}\,\lambda\ge\mu/2$ and $|\lambda|\le R$, then
		\begin{equation}\label{4}
			\|\boldsymbol z\|_{V_u}
			+\|\lambda\boldsymbol z\|_{L^2}
			+\|\vartheta\|_{V_\vartheta}
			\le C(\mu,R)
			\bigl(\|F_u\|_{V_u'}+\|F_\vartheta\|_{V_\vartheta'}\bigr),
		\end{equation}
		where $C(\mu,R)$ is independent of $\varepsilon$ and $\lambda$.
	\end{lemma}
	
	\begin{proof}
		Multiplying the first equation in \eqref{3} by
		$\overline{\lambda}$ and adding the second gives an equivalent
		variational problem with form $\mathcal B_\lambda^+$ and load
		$\overline{\lambda}F_u(\boldsymbol w)+F_\vartheta(\eta)$.	
		With $(\boldsymbol w,\eta)=(\boldsymbol z,\vartheta)$, the coupling terms
		cancel in the real part. The mass terms are nonnegative. By
		\eqref{ass:A1}--\eqref{ass:A2}, the real part of the memory term is
		nonnegative because its frequency factor satisfies
		$\mathrm{Re}\bigl(\overline{\lambda}\lambda^{\alpha^\varepsilon(\boldsymbol{x})}\bigr)
		=|\lambda|^2\mathrm{Re}\bigl(\lambda^{\alpha^\varepsilon(\boldsymbol{x})-1}\bigr)>0$
		for $|\arg\lambda|<\pi/2$ and $0<\alpha^\varepsilon(\boldsymbol{x})<1$. Thus
		\begin{equation}\label{5}
			\mathrm{Re}\,\mathcal B_\lambda^+
			\bigl((\boldsymbol z,\vartheta),(\boldsymbol z,\vartheta)\bigr)
			\ge (\mathrm{Re}\,\lambda)
			\mathfrak a_\varepsilon(\boldsymbol z,\boldsymbol z)
			+k_\varepsilon(\vartheta,\vartheta)
			\ge c\bigl((\mathrm{Re}\,\lambda)\|\boldsymbol z\|_{V_u}^2
			+\|\vartheta\|_{V_\vartheta}^2\bigr),
		\end{equation}
		where $c>0$ is independent of $\varepsilon$ and $\lambda$.
		Since $\mathcal B_\lambda^+$ is bounded on $V\times V$ for each fixed
		$\lambda$, the Lax--Milgram theorem gives unique solvability.
		
		If $\mathrm{Re}\,\lambda\ge\mu/2$ and $|\lambda|\le R$, \eqref{5}
		yields a uniform lower bound in $V$, and the load has dual norm bounded by
		$R\|F_u\|_{V_u'}+\|F_\vartheta\|_{V_\vartheta'}$.
		This yields the bound for
		$\|\boldsymbol z\|_{V_u}+\|\vartheta\|_{V_\vartheta}$.
		Korn's inequality gives
		$\|\lambda\boldsymbol z\|_{L^2}\le CR\|\boldsymbol z\|_{V_u}$,
		which completes \eqref{4}.
	\end{proof}
	Fix $\omega\in(\pi/2,\pi/(2-\alpha_*))$ and set $\Sigma_\omega=\{\lambda\ne0:|\arg\lambda|\le\omega\}$. For $\lambda=re^{i\varphi}\in\Sigma_\omega$, define
	\begin{equation}\label{6}
		E_\lambda(\boldsymbol z,\vartheta)^2
		=r^2\|\boldsymbol z\|_{L^2}^2+r^{\alpha_*}\|\boldsymbol z\|_{V_u}^2
		+\|\vartheta\|_{L^2}^2+r^{-1}\|\vartheta\|_{V_\vartheta}^2.
	\end{equation}
	
	\begin{lemma}\label{lem:2.3}
		Under \eqref{ass:A1}--\eqref{ass:A2}, there exist $R\ge1$ and $C>0$ independent of $\varepsilon$ and $\lambda$ such that \eqref{3} is uniquely solvable for $\lambda\in\Sigma_\omega$ with $r=|\lambda|\ge R$. Its solution satisfies
		\begin{equation}\label{7}
			E_\lambda(\boldsymbol z,\vartheta)\le C\bigl(r^{-\alpha_*/2}\|F_u\|_{V_u'}
			+r^{-1/2}\|F_\vartheta\|_{V_\vartheta'}\bigr).
		\end{equation}
	\end{lemma}
	\begin{proof}
		Multiply the two equations in \eqref{3} by
		$e^{-i(2+\alpha_*)\varphi/2}$ and $r^{-1}e^{-i\varphi/2}$,
		respectively, and add them. Denote the resulting form and load
		by $\mathcal B_\lambda$ and $\mathcal F_\lambda$.
		
		Set $c_\omega=\cos((2-\alpha_*)\omega/2)>0$.
		When $(\boldsymbol w,\eta)=(\boldsymbol z,\vartheta)$, the rotated mechanical mass, memory, and thermal diagonal terms
		have phase angles $(2-\alpha_*)\varphi/2$,
		$(\alpha^\varepsilon(\boldsymbol{x})-(2+\alpha_*)/2)\varphi$, and $\pm\varphi/2$,
		respectively. Since $0<\alpha_*\le\alpha^\varepsilon(\boldsymbol{x})<1$ a.e. in $\Omega$ and
		$|\varphi|\le\omega<\pi/(2-\alpha_*)$, each of their cosines is at least $c_\omega$.
		
		Set $\beta_*=\min\{1,\tau_*^{\alpha^*}\}>0$. By \eqref{ass:A2},
		$\bigl(\tau^\varepsilon(\boldsymbol{x})\bigr)^{\alpha^\varepsilon(\boldsymbol{x})}\ge\beta_*$
		for a.e. $\boldsymbol{x}\in\Omega$. For $r\ge1$ and $c_\omega\beta_*r^{\alpha_*}\ge2$,
		\begin{align*}
			&\operatorname{Re}\!\left[e^{-i(2+\alpha_*)\varphi/2}
			\Bigl(1+\lambda^{\alpha^\varepsilon(\boldsymbol{x})}
			\bigl(\tau^\varepsilon(\boldsymbol{x})\bigr)^{\alpha^\varepsilon(\boldsymbol{x})}\Bigr)\right]\ge c_\omega\beta_*r^{\alpha_*}-1
			\ge\frac{c_\omega\beta_*}{2}r^{\alpha_*}
		\end{align*}
		for a.e. $\boldsymbol{x}\in\Omega$. Moreover, the coupling terms satisfy
		\begin{align*}
			\Bigl|\mathrm{Re}\bigl[-e^{-i(2+\alpha_*)\varphi/2}\overline{d_\varepsilon(\boldsymbol z,\vartheta)}+e^{i\varphi/2}d_\varepsilon(\boldsymbol z,\vartheta)\bigr]\Bigr|&
			\le 2|d_\varepsilon(\boldsymbol z,\vartheta)|
			\le 2C_d\|\boldsymbol z\|_{V_u}\|\vartheta\|_{L^2}\\
			&\le C_d r^{-\alpha_*/2}E_\lambda(\boldsymbol z,\vartheta)^2.	
		\end{align*}
		Combining these bounds with \eqref{ass:A1}--\eqref{ass:A2} gives
		\begin{align*}
				&\mathrm{Re}\,\mathcal B_\lambda\bigl((\boldsymbol z,\vartheta),(\boldsymbol z,\vartheta)\bigr)
		\ge c_\omega\bigl[r^2 m_\varepsilon(\boldsymbol z,\boldsymbol z)+s_\varepsilon(\vartheta,\vartheta)+r^{-1}k_\varepsilon(\vartheta,\vartheta)\bigr]\\
			&\quad+\frac{c_\omega\beta_*}{2}r^{\alpha_*}\mathfrak a_\varepsilon(\boldsymbol z,\boldsymbol z)
			-C_d r^{-\alpha_*/2}E_\lambda(\boldsymbol z,\vartheta)^2
			\ge (c_0-C_d r^{-\alpha_*/2})E_\lambda(\boldsymbol z,\vartheta)^2,
		\end{align*}
		with $c_0,C_d>0$ independent of $\varepsilon$ and $\lambda$. Choose $R\ge1$ so that $c_\omega\beta_*R^{\alpha_*}\ge2$ and $C_d R^{-\alpha_*/2}\le c_0/2$.
		
		For each fixed $\lambda\in\Sigma_\omega$ with $r\ge R$, $\mathcal B_\lambda$ is bounded and coercive on $V$, and the scaled load satisfies $|\mathcal F_\lambda(\boldsymbol w,\eta)| \le \bigl(r^{-\alpha_*/2}\|F_u\|_{V_u'} + r^{-1/2}\|F_\vartheta\|_{V_\vartheta'}\bigr) E_\lambda(\boldsymbol w,\eta)$. The Lax--Milgram theorem gives unique solvability, and testing with $(\boldsymbol w,\eta)=(\boldsymbol z,\vartheta)$ yields \eqref{7} with $C=2/c_0$.				
	\end{proof}
	For $t>0$, we invert the transform along the hyperbolic contour
	$\Gamma$ \cite{ref:LopezLubichSchadle2008}:
	\begin{equation}\label{8}
		\lambda(\theta)=\mu\bigl(1-\sin(\sigma-i\theta)\bigr),
		\qquad \theta\in\mathbb R.
	\end{equation}
	Given $\omega$ and $R$ from Lemma~\ref{lem:2.3}, choose $\mu>0$
	and $\sigma$ such that
	\begin{equation}\label{9}
		0<\sigma<\omega-\frac{\pi}{2},\qquad
		\sin\sigma\Bigl(2+\frac{R}{\mu}\Bigr)\le\frac12.
	\end{equation}
	At height $y=\mu\cos\sigma\sinh\theta$, the contour has real part
	$x_\Gamma(y)=\mu(1-\sin\sigma\cosh\theta)$, so $\lambda=x+iy$ lies on or to the right of $\Gamma$ if and only if
	$x\ge x_\Gamma(y)$.

\begingroup
\setlength{\abovedisplayskip}{3pt}
\setlength{\belowdisplayskip}{3pt}
\setlength{\abovedisplayshortskip}{3pt}
\setlength{\belowdisplayshortskip}{3pt}
\begin{theorem}\label{cor:2.4}
	Let $\Gamma$ satisfy \eqref{8}--\eqref{9}.
	For every $\lambda$ on or to the right of $\Gamma$, the frequency-domain problem \eqref{3} is well-posed uniformly in $\varepsilon$. Specifically, the variational
	operator $\mathcal L_\varepsilon(\lambda): V \to V'$ associated with
	the left-hand side of \eqref{3} is invertible, and the unique solution
	of \eqref{3} satisfies
	\begin{equation}\label{10}
		\|\boldsymbol z\|_{V_u}
		+\|\lambda\boldsymbol z\|_{L^2}
		+\|\vartheta\|_{V_\vartheta}
		\le C(1+|\lambda|)^{1/2}
		\bigl(\|F_u\|_{V_u'}+\|F_\vartheta\|_{V_\vartheta'}\bigr),
	\end{equation}
	with $C$ independent of $\varepsilon$ and $\lambda$.
\end{theorem}
\begin{proof}
	Write $\lambda=x+iy$, set $r=|\lambda|$, and let $\lambda(\theta)$
	be the point on $\Gamma$ at height $y$.
	
	For $r\le R$, we have $|y|\le R$. By \eqref{9} and
	$\cos\sigma\ge1-\sin\sigma$,
	\[
		\sin\sigma\cosh\theta
		=\sqrt{\sin^2\sigma+(y/\mu)^2\tan^2\sigma}
		\le \frac{\sin\sigma(1+R/\mu)}{\cos\sigma}
		\le \frac{\tfrac12-\sin\sigma}{1-\sin\sigma}
		\le \frac12.
	\]
	Since $\lambda$ lies on or to the right of $\Gamma$, it follows that
	\begin{equation*}
		\operatorname{Re}\lambda=x\ge x_\Gamma(y)\ge\frac{\mu}{2},
		\qquad r\le R.
	\end{equation*}
	Lemma~\ref{lem:right-half-plane} gives invertibility and
	\eqref{4}, which implies \eqref{10}.
	
	For $r>R$, the contour geometry gives
	\[
	x+|y|\tan\sigma
	\ge \mu\bigl(1-\sin\sigma\,e^{-|\theta|}\bigr)>0.
	\]
	Thus $|\arg\lambda|<\pi/2+\sigma<\omega$, and
	Lemma~\ref{lem:2.3} applies. Since $r\ge1$, \eqref{6} gives
	\[
	\|\boldsymbol z\|_{V_u}
	+\|\lambda\boldsymbol z\|_{L^2}
	+\|\vartheta\|_{V_\vartheta}
	\le 3r^{1/2}E_\lambda(\boldsymbol z,\vartheta).
	\]
	Combining this bound with \eqref{7} yields \eqref{10}.
\end{proof}
\endgroup

	Denote by $\mathcal D_\Gamma$ the closed region between $\Gamma$ and
	the Bromwich line $\mathrm{Re}\,\lambda=\gamma_B>\mu$.
	Assume that the transforms $\widehat{\boldsymbol f}$, $\widehat r$,
	$\widehat{\bar{\boldsymbol d}}$, $\widehat{\bar q}$, and $\widehat{\bar{\boldsymbol u}}$ extend
	holomorphically to a neighborhood
	of $\mathcal D_\Gamma$ and satisfy
	\begin{equation}\label{11}
		\begin{aligned}
			&\|\widehat{\boldsymbol f}(\cdot,\lambda)\|_{(L^2(\Omega))^3}
			+\|\widehat r(\cdot,\lambda)\|_{L^2(\Omega)}
			+|\lambda^2\widehat{\bar{\boldsymbol u}}(\lambda)|\\
			&\quad
			+\|\widehat{\bar{\boldsymbol d}}(\cdot,\lambda)\|_{(L^2(\partial\Omega_\sigma))^3}
			+\|\widehat{\bar q}(\cdot,\lambda)\|_{L^2(\partial\Omega_q)}
			\le C(1+|\lambda|)^{q_0},
			\qquad \lambda\in\mathcal D_\Gamma,
		\end{aligned}
	\end{equation}
	for some $C>0$ and $q_0\ge0$.
	
	Because $\mathcal L_\varepsilon(\lambda): V \to V'$ is holomorphic off
	the nonpositive real axis and invertible on $\mathcal D_\Gamma$
	by Theorem~\ref{cor:2.4}, its inverse is holomorphic in a
	neighborhood of $\mathcal D_\Gamma$. Thus
	$\widehat{\mathring{\boldsymbol Z}}^\varepsilon
	=\mathcal L_\varepsilon(\lambda)^{-1}(F_u,F_\vartheta)$
	extends $(\widehat{\mathring{\boldsymbol u}}^\varepsilon,\widehat\vartheta^\varepsilon)$
	to that neighborhood,  and the coupled solution
	$\widehat{\boldsymbol Z}^\varepsilon
	=(\widehat{\boldsymbol u}^\varepsilon,\widehat\vartheta^\varepsilon)
	=(\widehat{\mathring{\boldsymbol u}}^\varepsilon+\widehat{\bar{\boldsymbol u}}(\lambda),\widehat\vartheta^\varepsilon)$
	extends in $X:=(H^1(\Omega))^3\times H^1(\Omega)$. 
	Since $\mathcal D_\Gamma$ stays away from zero, \eqref{11}, the load definitions following \eqref{3}, Korn's and Poincar\'e's inequalities, the trace inequality, and \eqref{10} yield $\|\widehat{\boldsymbol Z}^\varepsilon(\lambda)\|_X \le C(1+|\lambda|)^p$ for $\lambda\in\mathcal D_\Gamma$, where $p=\max\{1,q_0\}+1/2$.
	
	Following \cite{ref:LopezPalenciaSchadle2006}, choose an integer
	$m>p+1$. The regularized transform
	$\lambda^{-m}\widehat{\boldsymbol Z}^\varepsilon$ is absolutely
	integrable on the Bromwich line and inverts to the $m$-fold time
	integral of $\boldsymbol Z^\varepsilon$ from $t=0$.
	For fixed $t>0$, the horizontal connecting integrals at heights
	$\pm Y$ are $O(Y^{p-m})$ and vanish as $Y\to\infty$, so
	Cauchy's theorem deforms the regularized inversion
	integral onto $\Gamma$. The super-exponential decay of
	$e^{\lambda(\theta)t}$ as $|\theta|\to\infty$, uniform on compact
	positive-time intervals, permits $m$ differentiations under the
	integral, canceling $\lambda^{-m}$ and giving
	\begin{equation}\label{12}
		\boldsymbol Z^\varepsilon(t)
		=\frac{1}{2\pi i}\int_\Gamma
		e^{\lambda t}\widehat{\boldsymbol Z}^\varepsilon(\lambda)\,d\lambda
		=\frac{1}{2\pi i}\int_{-\infty}^{\infty}
		e^{\lambda(\theta)t}
		\widehat{\boldsymbol Z}^\varepsilon\bigl(\lambda(\theta)\bigr)
		\lambda'(\theta)\,d\theta,
		\quad 0<t\le T.
	\end{equation}
	\subsection{HOMS formulation for the frequency-domain coupled problem}
	We denote by $\bigl(\widehat{\boldsymbol{u}}^0(\boldsymbol{x},\lambda), \widehat{\vartheta}^0(\boldsymbol{x},\lambda)\bigr)^\top$ the solution of the frequency-domain macroscopic homogenized system \eqref{16} below. For \eqref{2}, we construct the frequency-domain low-order multiscale (LOMS) and HOMS asymptotic solutions, respectively:
	\begingroup
	\setlength{\abovedisplayskip}{2pt}
	\setlength{\belowdisplayskip}{2pt}
	\setlength{\abovedisplayshortskip}{2pt}
	\setlength{\belowdisplayshortskip}{2pt}
\begin{equation}\label{13}
	\left\{
	\begin{aligned}
		\widehat{u}_i^{\varepsilon,1}(\boldsymbol{x},\lambda)
		&= \widehat{u}_i^0 + \varepsilon\biggl[N_i^{kl}\frac{\partial\widehat{u}_k^0}{\partial x_l}
		- R_i\widehat{\vartheta}^0\biggr], \\[1pt]
		\widehat{\vartheta}^{\varepsilon,1}(\boldsymbol{x},\lambda)
		&= \widehat{\vartheta}^0 + \varepsilon M^p\frac{\partial\widehat{\vartheta}^0}{\partial x_p}, \\[1pt]
		\widehat{u}_i^{\varepsilon,2}(\boldsymbol{x},\lambda)
		&= \widehat{u}_i^{\varepsilon,1}
		+ \varepsilon^2\biggl[N_i^{klp}\frac{\partial^2\widehat{u}_k^0}{\partial x_p\partial x_l}
		+ \Theta_i^p\frac{\partial\widehat{\vartheta}^0}{\partial x_p}
		+ K_i^m\bigl(\lambda^2\widehat{u}_m^0 - \lambda\phi_m - \psi_m\bigr)\biggr], \\[1pt]
		\widehat{\vartheta}^{\varepsilon,2}(\boldsymbol{x},\lambda)
		&= \widehat{\vartheta}^{\varepsilon,1}
		+ \varepsilon^2\biggl[M^{pq}\frac{\partial^2\widehat{\vartheta}^0}{\partial x_p\partial x_q}
		+ \lambda G^{kl}\frac{\partial\widehat{u}_k^0}{\partial x_l} + \lambda\psi_\vartheta\widehat{\vartheta}^0\biggr].
	\end{aligned}
	\right.
\end{equation}
		
	Let $H_{\mathrm{per}}^1(\mathcal{Y})$ denote the closure in $H^1(\mathcal{Y})$ of smooth $1$-periodic functions on $\mathcal{Y}$, and set
	$\displaystyle V_{\mathrm{per}} := \bigl\{\boldsymbol{v}\in(H_{\mathrm{per}}^1(\mathcal{Y}))^3 : \int_{\mathcal{Y}}\boldsymbol{v}\,d\boldsymbol{y}=\mathbf{0}\bigr\}$.
	All low- and high-order auxiliary cell functions $\chi$ in \eqref{13} are $1$-periodic in $\boldsymbol{y}$ and satisfy $\displaystyle\int_{\mathcal{Y}}\chi\,d\boldsymbol{y}=0$. For brevity, we omit $(\boldsymbol{y},\lambda)$, $(\boldsymbol{y})$, $(\boldsymbol{x},\lambda)$, and $(\boldsymbol{x})$ below where clear.

	The low-order cell functions $\boldsymbol{N}^{kl}$, $M^p$, and $\boldsymbol{R}$ ($k,l,p=1,2,3$) satisfy in $\mathcal{Y}$
	\begin{equation}\label{14}
		\begin{aligned}
			-\frac{\partial}{\partial y_j}\!\left(\widetilde{C}_{ijmn}\frac{\partial N_m^{kl}}{\partial y_n}\right)
			&= \frac{\partial \widetilde{C}_{ijkl}}{\partial y_j}, \qquad
			-\frac{\partial}{\partial y_i}\!\left(K_{ij}\frac{\partial M^p}{\partial y_j}\right)
			= \frac{\partial K_{ip}}{\partial y_i}, \\[2pt]
			-\frac{\partial}{\partial y_j}\!\left(\widetilde{C}_{ijmn}\frac{\partial R_m}{\partial y_n}\right)
			&= \frac{\partial B_{ij}}{\partial y_j}.
		\end{aligned}
	\end{equation}
	With these low-order cell functions, the macroscopic homogenized material parameters are defined by
	\begin{equation}\label{15}
		\begin{alignedat}{2}
			\langle\rho\rangle &= \int_{\mathcal{Y}}\rho\,d\boldsymbol{y},
			&\quad
			K_{ip}^H &= \int_{\mathcal{Y}}\!\left(K_{ip} + K_{ij}\frac{\partial M^p}{\partial y_j}\right)d\boldsymbol{y}, \\[1pt]
			\widetilde{C}_{ijkl}^H(\lambda) &= \int_{\mathcal{Y}}\!\left(\widetilde{C}_{ijkl} + \widetilde{C}_{ijmn}\frac{\partial N_m^{kl}}{\partial y_n}\right)d\boldsymbol{y},
			&\quad
			B_{ip}^H(\lambda) &= \int_{\mathcal{Y}}\!\left(B_{ip} + \widetilde{C}_{ipmn}\frac{\partial R_m}{\partial y_n}\right)d\boldsymbol{y}, \\[1pt]
			b_{kl}^H(\lambda) &= \int_{\mathcal{Y}}\!\left(B_{kl} + B_{ij}\frac{\partial N_i^{kl}}{\partial y_j}\right)d\boldsymbol{y},
			&\quad
			\widehat{S}(\lambda) &= \int_{\mathcal{Y}}\!\left(\rho c - T_{\mathrm{ref}}B_{ij}\frac{\partial R_i}{\partial y_j}\right)d\boldsymbol{y}.
		\end{alignedat}
	\end{equation}
	Subsequently, the homogenized pair $\bigl(\widehat{\boldsymbol{u}}^0,\widehat{\vartheta}^0\bigr)^\top$ satisfies the coupled frequency-domain macroscopic homogenized system
	\begin{equation}\label{16}
		\left\{
		\begin{aligned}
			&\lambda^2\langle\rho\rangle\widehat{u}_i^0
			+ \frac{\partial}{\partial x_j}\bigl(B_{ij}^H\widehat{\vartheta}^0\bigr)
			- \frac{\partial}{\partial x_j}\!\left(\widetilde{C}_{ijkl}^H\frac{\partial\widehat{u}_k^0}{\partial x_l}\right)
			= \widehat{f}_i + \langle\rho\rangle(\lambda\phi_i + \psi_i)
			\ \text{in }\Omega, \\[1pt]
			&\lambda\widehat{S}\widehat{\vartheta}^0
			+ \lambda T_{\mathrm{ref}}b_{kl}^H\frac{\partial\widehat{u}_k^0}{\partial x_l}
			- \frac{\partial}{\partial x_i}\!\left(K_{ip}^H\frac{\partial\widehat{\vartheta}^0}{\partial x_p}\right)
			= \widehat{r}
			\ \text{in }\Omega, \\[1pt]
			&\widehat{u}_i^0 = \widehat{\bar{u}}_i \ \text{on }\partial\Omega_u, \quad
			\widehat{\vartheta}^0 = 0 \ \text{on }\partial\Omega_T, \quad
			K_{ip}^H\frac{\partial\widehat{\vartheta}^0}{\partial x_p}n_i = \widehat{\bar{q}} \ \text{on }\partial\Omega_q, \\[1pt]
			&\left(\widetilde{C}_{ijkl}^H\frac{\partial\widehat{u}_k^0}{\partial x_l}
			- B_{ij}^H\widehat{\vartheta}^0\right)n_j = \widehat{\bar{d}}_i \ \text{on }\partial\Omega_\sigma.
		\end{aligned}
		\right.
	\end{equation}
	\endgroup
	
	\begin{proposition}\label{prop:3.1}
		Under assumptions \eqref{ass:A1}--\eqref{ass:A2}, the macroscopic homogenized material parameters in \eqref{15} satisfy $B_{ij}^H(\lambda) = b_{ij}^H(\lambda)$ for every $\lambda\in\Gamma$, preserving macroscopic thermo-mechanical reciprocity.
	\end{proposition}
	
	\begin{proof}
	 The cell equations for $\boldsymbol N^{kl}$ and $\boldsymbol R$ in \eqref{14} have the weak formulations on $V_{\mathrm{per}}$:
		\begin{equation}\label{17}
			\begin{aligned}
				\int_{\mathcal{Y}}\widetilde{C}_{ijmn}\frac{\partial N_m^{kl}}{\partial y_n}\frac{\partial v_i}{\partial y_j}\,d\boldsymbol{y}
				&= -\int_{\mathcal{Y}}\widetilde{C}_{ijkl}\frac{\partial v_i}{\partial y_j}\,d\boldsymbol{y},
				\qquad \forall\,\boldsymbol{v}\in V_{\mathrm{per}}, \\
				\int_{\mathcal{Y}}\widetilde{C}_{ijmn}\frac{\partial R_m}{\partial y_n}\frac{\partial v_i}{\partial y_j}\,d\boldsymbol{y}
				&= -\int_{\mathcal{Y}}B_{ij}\frac{\partial v_i}{\partial y_j}\,d\boldsymbol{y},
				\qquad \forall\,\boldsymbol{v}\in V_{\mathrm{per}}.
			\end{aligned}
		\end{equation}
		Testing the second identity in \eqref{17} with $\boldsymbol{v}=\boldsymbol{N}^{kl}$, invoking the symmetry $\widetilde{C}_{ijmn}=\widetilde{C}_{mnij}$, and testing the first identity with $\boldsymbol{v}=\boldsymbol{R}$ yields
		\begin{equation*}
			\begin{aligned}
				\int_{\mathcal{Y}}B_{ij}\frac{\partial N_i^{kl}}{\partial y_j}\,d\boldsymbol{y}
				&= -\int_{\mathcal{Y}}\widetilde{C}_{ijmn}\frac{\partial R_m}{\partial y_n}\frac{\partial N_i^{kl}}{\partial y_j}\,d\boldsymbol{y}\\
				&= -\int_{\mathcal{Y}}\widetilde{C}_{mnij}\frac{\partial N_i^{kl}}{\partial y_j}\frac{\partial R_m}{\partial y_n}\,d\boldsymbol{y}
				= \int_{\mathcal{Y}}\widetilde{C}_{klmn}\frac{\partial R_m}{\partial y_n}\,d\boldsymbol{y}.
			\end{aligned}
		\end{equation*}
		Substituting this identity into the definitions of $B_{kl}^H(\lambda)$ and $b_{kl}^H(\lambda)$ in \eqref{15} completes the proof.
	\end{proof}
	
	Finally, the high-order auxiliary cell functions $\boldsymbol{N}^{klp}$, $M^{pq}$, $\boldsymbol{\Theta}^p$, $\boldsymbol{K}^a$, $G^{kl}$, and $\psi_\vartheta$ ($k,l,p,q,a=1,2,3$) satisfy the frequency-decoupled static cell problems in $\mathcal{Y}$:
	\begingroup
	\allowdisplaybreaks
	\setlength{\jot}{2pt}
	\begin{gather}
		-\frac{\partial}{\partial y_j}\!\left(\widetilde{C}_{ijmn}\frac{\partial N_m^{klp}}{\partial y_n}\right)
		= \widetilde{C}_{ipkl} + \widetilde{C}_{ipmn}\frac{\partial N_m^{kl}}{\partial y_n}
		+ \frac{\partial}{\partial y_j}\bigl(\widetilde{C}_{ijmp}N_m^{kl}\bigr) - \widetilde{C}_{ipkl}^H, \label{18} \\
		-\frac{\partial}{\partial y_i}\!\left(K_{ij}\frac{\partial M^{pq}}{\partial y_j}\right)
		= K_{qp} + K_{qj}\frac{\partial M^p}{\partial y_j}
		+ \frac{\partial}{\partial y_i}\bigl(K_{iq}M^p\bigr) - K_{qp}^H, \label{19} \\
		-\frac{\partial}{\partial y_j}\!\left(\widetilde{C}_{ijmn}\frac{\partial \Theta_m^p}{\partial y_n}\right)
		= B_{ip}^H - B_{ip} - \widetilde{C}_{ipmn}\frac{\partial R_m}{\partial y_n}
		- \frac{\partial}{\partial y_j}\bigl(\widetilde{C}_{ijmp}R_m + B_{ij}M^p\bigr), \label{20} \\
		-\frac{\partial}{\partial y_i}\!\left(K_{ij}\frac{\partial G^{kl}}{\partial y_j}\right)
		= T_{\mathrm{ref}}\!\left(b_{kl}^H - B_{kl}
		- B_{ij}\frac{\partial N_i^{kl}}{\partial y_j}\right), \label{21} \\
		-\frac{\partial}{\partial y_j}\!\left(\widetilde{C}_{ijmn}\frac{\partial K_m^a}{\partial y_n}\right)
		= \bigl(\langle\rho\rangle - \rho\bigr)\delta_{ia},\label{22} \\
		-\frac{\partial}{\partial y_i}\!\left(K_{ij}\frac{\partial \psi_\vartheta}{\partial y_j}\right)
		= \widehat{S} - \rho c + T_{\mathrm{ref}}B_{ij}\frac{\partial R_i}{\partial y_j}, \label{23}
	\end{gather}
	\endgroup
	where $\delta_{ia}$ denotes the Kronecker delta.
	
	\section{Error analysis of multiscale asymptotic solutions}\label{sec:error_multiscale}
	\subsection{Local residual analysis of the momentum and thermal energy balances}
	We first examine the local balance residuals of the asymptotic approximations from Section~\ref{sec:multiscale}. Define $\widehat{u}_{\Delta i}^{\varepsilon,s} = \widehat{u}_i^\varepsilon - \widehat{u}_i^{\varepsilon,s}$ and $\widehat{\vartheta}_\Delta^{\varepsilon,s} = \widehat{\vartheta}^\varepsilon - \widehat{\vartheta}^{\varepsilon,s}$ ($s=1,2$). Substituting $(\widehat{\boldsymbol{u}}_\Delta^{\varepsilon,s}, \widehat{\vartheta}_\Delta^{\varepsilon,s})^\top$ into \eqref{2} yields the residual system
	\begingroup
	\setlength{\abovedisplayskip}{2pt}
	\setlength{\belowdisplayskip}{2pt}
	\setlength{\abovedisplayshortskip}{2pt}
	\setlength{\belowdisplayshortskip}{2pt}
	\begin{equation}\label{24}
		\left\{\!
		\begin{aligned}
			&\lambda^2\rho^\varepsilon \widehat{u}_{\Delta i}^{\varepsilon,s}
			+ \frac{\partial}{\partial x_j}\bigl(B_{ij}^\varepsilon \widehat{\vartheta}_\Delta^{\varepsilon,s}\bigr)
			- \frac{\partial}{\partial x_j}\!\left(\widetilde{C}_{ijkl}^\varepsilon(\lambda)\frac{\partial\widehat{u}_{\Delta k}^{\varepsilon,s}}{\partial x_l}\right)
			= \widehat{\mathcal{F}}_{0,i}^{\varepsilon,s} \quad \text{in }\Omega, \\[3pt]
			&\lambda\rho^\varepsilon c^\varepsilon \widehat{\vartheta}_\Delta^{\varepsilon,s}
			+ \lambda T_{\mathrm{ref}}B_{ij}^\varepsilon\frac{\partial\widehat{u}_{\Delta i}^{\varepsilon,s}}{\partial x_j}
			- \frac{\partial}{\partial x_i}\!\left(K_{ij}^\varepsilon\frac{\partial\widehat{\vartheta}_\Delta^{\varepsilon,s}}{\partial x_j}\right)
			= \widehat{\mathcal{F}}_1^{\varepsilon,s} \quad \text{in }\Omega, \\[3pt]
			&\widehat{u}_{\Delta i}^{\varepsilon,s} = \widehat{u}_i^0 - \widehat{u}_i^{\varepsilon,s} \quad \text{on }\partial\Omega_u, \qquad
			\widehat{\vartheta}_\Delta^{\varepsilon,s} = -\widehat{\vartheta}^{\varepsilon,s} \quad \text{on }\partial\Omega_T, \\[3pt]
			&\Bigl[\widetilde{C}_{ijkl}^\varepsilon(\lambda)\frac{\partial\widehat{u}_{\Delta k}^{\varepsilon,s}}{\partial x_l}
			\!-\! B_{ij}^\varepsilon\widehat{\vartheta}_\Delta^{\varepsilon,s}\Bigr]\!n_j
			\!=\! \widehat{\bar{d}}_i \!-\! \Bigl[\widetilde{C}_{ijkl}^\varepsilon(\lambda)\frac{\partial\widehat{u}_k^{\varepsilon,s}}{\partial x_l}
			\!-\! B_{ij}^\varepsilon\widehat{\vartheta}^{\varepsilon,s}\Bigr]\!n_j \;\text{on }\partial\Omega_\sigma, \\[3pt]
			&n_i K_{ij}^\varepsilon\frac{\partial\widehat{\vartheta}_\Delta^{\varepsilon,s}}{\partial x_j}
			= \widehat{\bar{q}} - n_i K_{ij}^\varepsilon\frac{\partial\widehat{\vartheta}^{\varepsilon,s}}{\partial x_j} \quad \text{on }\partial\Omega_q.
		\end{aligned}
		\right.
	\end{equation}
	\endgroup
For the LOMS method, the local balance residual sources are $\widehat{\mathcal{F}}_{0,i}^{\varepsilon,1} = \widehat{R}_{0,i}^{(0)} + \varepsilon\widehat{R}_{0,i}^{(1)}$ and $\widehat{\mathcal{F}}_1^{\varepsilon,1} = \widehat{R}_1^{(0)} + \varepsilon\widehat{R}_1^{(1)}$, whereas for the HOMS method, they admit the decompositions $\displaystyle\widehat{\mathcal{F}}_{0,i}^{\varepsilon,2} = \varepsilon\widehat{g}_{0,i}^\varepsilon + \varepsilon^2\frac{\partial}{\partial x_j}\widehat{P}_{0,ij}^\varepsilon$ and $\displaystyle\widehat{\mathcal{F}}_1^{\varepsilon,2} = \varepsilon\widehat{g}_1^\varepsilon + \varepsilon^2\frac{\partial}{\partial x_i}\widehat{P}_{1,i}^\varepsilon$, where the specific expressions of these residual functions are straightforward to obtain and are presented in Appendix~\ref{app:residuals}.

	According to  \eqref{24}, the LOMS solutions retain the $O(1)$ residuals $\widehat{R}_{0,i}^{(0)}(\boldsymbol{x},\boldsymbol{y},\lambda)$ and $\widehat{R}_1^{(0)}(\boldsymbol{x},\boldsymbol{y},\lambda)$. Consequently, these solutions cannot achieve local momentum and heat balance in the pointwise sense. In contrast, the HOMS solutions completely eliminate these zeroth-order residuals through high-order correctors, reducing both pointwise residuals to $O(\varepsilon)$ and effectively restoring local physical conservation. The stringent accuracy requirements of engineering computations therefore motivate the development of higher-order approximations with $O(\varepsilon)$ accuracy. This constitutes the fundamental motivation for the HOMS method proposed here for nonlocal-in-time fractional thermo-viscoelastic coupled  problems in composite materials.
	
	\subsection{Global error estimate for the HOMS approximation}
	Denote by $\mathcal C(\lambda)$ the collection of cell functions in \eqref{13}. Assume that their periodic extensions satisfy
	\begin{equation}\label{25}
		\sum_{\chi\in\mathcal C(\lambda)}\|\chi\|_{W^{1,\infty}(\mathcal Y)}
		\le C(1+|\lambda|)^{p},
		\qquad \lambda\in\Gamma,
	\end{equation}
	with $C>0$ and $p\ge0$ independent of $\varepsilon$ and $\lambda$. Recall $X=(H^1(\Omega))^3\times H^1(\Omega)$ and set $V'=V_u'\times V_\vartheta'$. Write $\widehat{\boldsymbol Z}^0=(\widehat{\boldsymbol u}^0,\widehat\vartheta^0)$ and $\widehat{\boldsymbol Z}^{\varepsilon,2}=(\widehat{\boldsymbol u}^{\varepsilon,2},\widehat\vartheta^{\varepsilon,2})$ for the homogenized and HOMS pairs in \eqref{16} and \eqref{13}, respectively. For fixed $\tau_0\in(0,T)$, define the time-domain HOMS solution $\boldsymbol Z^{\varepsilon,2}=(\boldsymbol u^{\varepsilon,2},\vartheta^{\varepsilon,2})$ by
	\begin{equation}\label{26}
		\boldsymbol Z^{\varepsilon,2}(t)
		=\frac{1}{2\pi i}\int_\Gamma
		e^{\lambda t}\widehat{\boldsymbol Z}^{\varepsilon,2}(\lambda)\,d\lambda,
		\qquad t\in[\tau_0,T].
	\end{equation}
	
	\begin{theorem}\label{thm:3.1}
		Let $\boldsymbol Z^\varepsilon=(\boldsymbol u^\varepsilon,\vartheta^\varepsilon)$
		be the weak solution of \eqref{1} represented by \eqref{12}. Suppose in addition that
		$\partial\Omega$ is smooth, $\boldsymbol\psi\in(H^2(\Omega))^3$, and
		$\widehat{\boldsymbol Z}^0$ is continuous along $\Gamma$ in
		$(H^3(\Omega))^3\times H^3(\Omega)$ and satisfies
		\begin{equation}\label{27}
			\|\widehat{\boldsymbol Z}^0(\lambda)\|_{(H^4(\Omega))^3\times H^4(\Omega)}
			\le C(1+|\lambda|)^{p},
			\qquad \lambda\in\Gamma,
		\end{equation}
		with $C>0$ and $p\ge0$ independent of $\varepsilon$ and
		$\lambda$. Then, for each fixed $\tau_0\in(0,T)$ and all sufficiently
		small $\varepsilon$, we obtain the global error estimate
		\begin{equation}\label{28}
			\|\boldsymbol Z^\varepsilon-\boldsymbol Z^{\varepsilon,2}\|_{L^\infty(\tau_0,T;X)}
			+ \left\|\frac{\partial}{\partial t}\bigl(\boldsymbol u^\varepsilon-\boldsymbol u^{\varepsilon,2}\bigr)\right\|_{L^\infty(\tau_0,T;(L^2(\Omega))^3)}
			\le C\varepsilon^{1/2},
		\end{equation}
		where $C>0$ is a constant independent of $\varepsilon$.
	\end{theorem}
	\begin{proof}
		Set $\widehat{\boldsymbol E}^\varepsilon
		= \widehat{\boldsymbol Z}^\varepsilon - \widehat{\boldsymbol Z}^{\varepsilon,2}$,
		and let $\widetilde{\mathcal L}_\varepsilon(\lambda): X \to V'$ be the extension
		of $\mathcal L_\varepsilon(\lambda)$ given by the left-hand side of
		\eqref{3}. 		Define
		\[
		\begin{alignedat}{2}
			\boldsymbol S_{\mathrm c}^\varepsilon
			&:= \widetilde C^\varepsilon e(\widehat{\boldsymbol u}^{\varepsilon,2})
			- B^\varepsilon\widehat\vartheta^{\varepsilon,2}
			- \varepsilon^2\widehat{\boldsymbol P}_0^\varepsilon, &\qquad
			\boldsymbol Q_{\mathrm c}^\varepsilon
			&:= K^\varepsilon\nabla\widehat\vartheta^{\varepsilon,2}
			- \varepsilon^2\widehat{\boldsymbol P}_1^\varepsilon, \\[2pt]
			\boldsymbol t_{\mathrm{res}}
			&:= \widehat{\bar{\boldsymbol d}} - \boldsymbol S_{\mathrm c}^\varepsilon\boldsymbol n \ \text{on }\partial\Omega_\sigma, &\qquad
			q_{\mathrm{res}}
			&:= \widehat{\bar q} - \boldsymbol Q_{\mathrm c}^\varepsilon\cdot\boldsymbol n \ \text{on }\partial\Omega_q.
		\end{alignedat}
		\]
		Applying Green's formula to the HOMS residual system \eqref{24} yields
		\begin{equation}\label{29}
			\widetilde{\mathcal L}_\varepsilon(\lambda)
			\widehat{\boldsymbol E}^\varepsilon = F = F_1 + F_2,
		\end{equation}
		where, for all $(\boldsymbol w,\eta)\in V$, with $(\cdot,\cdot)_\Omega$ and $\langle\cdot,\cdot\rangle_{\partial\Omega_*}$ denoting the $L^2$ pairings linear in their first arguments, 
		\begin{align*}
			F_1(\boldsymbol w,\eta)
			&= \varepsilon(\widehat{\boldsymbol g}_0^\varepsilon,\boldsymbol w)_\Omega
			- \varepsilon^2(\widehat{\boldsymbol P}_0^\varepsilon,\nabla\boldsymbol w)_\Omega
			+ \frac{1}{T_{\mathrm{ref}}}\Bigl[
			\varepsilon(\widehat g_1^\varepsilon,\eta)_\Omega
			- \varepsilon^2(\widehat{\boldsymbol P}_1^\varepsilon,\nabla\eta)_\Omega\Bigr], \\
			F_2(\boldsymbol w,\eta)
			&= \langle\boldsymbol t_{\mathrm{res}},\boldsymbol w\rangle_{\partial\Omega_\sigma}
			+ \frac{1}{T_{\mathrm{ref}}}\langle q_{\mathrm{res}},\eta\rangle_{\partial\Omega_q}.
		\end{align*}
		By \eqref{25}, \eqref{27}, and \eqref{48}--\eqref{49}, there exists $p_1 \ge 0$ independent of $\varepsilon$ and $\lambda$ such that $\|F_1\|_{V'} \le C\varepsilon(1 + |\lambda|)^{p_1}$. Furthermore, substituting \eqref{16} for $\widehat{\bar{\boldsymbol d}}$ and $\widehat{\bar q}$ gives
		\[
		\boldsymbol t_{\mathrm{res}}
		= \Bigl[\widetilde C^H e(\widehat{\boldsymbol u}^0)
		- B^H\widehat\vartheta^0
		- \boldsymbol S_{\mathrm c}^\varepsilon\Bigr]\boldsymbol n \quad \text{on }\partial\Omega_\sigma, \qquad
		q_{\mathrm{res}}
		= \bigl(K^H\nabla\widehat\vartheta^0 - \boldsymbol Q_{\mathrm c}^\varepsilon\bigr)\cdot\boldsymbol n \quad \text{on }\partial\Omega_q.
		\]
		Applying \cite{ref:Oleinik1992} together with \eqref{25} and \eqref{27}, we obtain $\|F_2\|_{V'} \le C\varepsilon^{1/2}(1 + |\lambda|)^{p_2}$ for some $p_2 \ge 0$ independent of $\varepsilon$ and $\lambda$.
		Consequently, setting $p_F = \max\{p_1,p_2\}$ and applying the triangle inequality yield
		\begin{equation}\label{30}
			\|F\|_{V'}
			\le \|F_1\|_{V'} + \|F_2\|_{V'}
			\le C\varepsilon^{1/2}(1 + |\lambda|)^{p_F},
			\qquad \lambda\in\Gamma.
		\end{equation}
		
		Next, choose smooth cut-off functions $m_{u,\varepsilon}$ and $m_{\vartheta,\varepsilon}$ that equal $1$ within distance $\varepsilon$ of $\partial\Omega_u$ and $\partial\Omega_T$, respectively, vanish beyond distance $2\varepsilon$, and satisfy $0 \le m_{j,\varepsilon} \le 1$ and $\|\nabla m_{j,\varepsilon}\|_{L^\infty} \le C/\varepsilon$ ($j=u,\vartheta$). We then define
		\begin{equation}\label{31}
			\boldsymbol D^\varepsilon
			= \bigl(m_{u,\varepsilon}(\widehat{\boldsymbol u}^{\varepsilon,2} - \widehat{\boldsymbol u}^0),
			m_{\vartheta,\varepsilon}(\widehat\vartheta^{\varepsilon,2} - \widehat\vartheta^0)\bigr), \qquad
			\widehat{\boldsymbol E}_{\mathrm{cut}}^\varepsilon
			= \widehat{\boldsymbol E}^\varepsilon + \boldsymbol D^\varepsilon \in V.
		\end{equation}
		Applying the product rule to $\nabla\boldsymbol D^\varepsilon$ together with \eqref{13}, \eqref{25}, \eqref{27}, and the $O(\varepsilon)$ volume of the cutoff strips (cf.~\cite[Chapter~7]{ref:34}) yields
		\begin{equation}\label{32}
			\|\boldsymbol D^\varepsilon\|_X
			\le C\varepsilon^{1/2}(1 + |\lambda|)^{p_b},
			\qquad \lambda\in\Gamma,
		\end{equation}
		for some $p_b \ge 0$ independent of $\varepsilon$ and $\lambda$. In turn, it follows from \eqref{29} and \eqref{31} that
		$\mathcal L_\varepsilon(\lambda)\widehat{\boldsymbol E}_{\mathrm{cut}}^\varepsilon
		= F + \widetilde{\mathcal L}_\varepsilon(\lambda)\boldsymbol D^\varepsilon$.
		Combining Theorem~\ref{cor:2.4},
		$\|\widetilde{\mathcal L}_\varepsilon(\lambda)\|_{X\to V'} \le C(1 + |\lambda|)^2$,
		and \eqref{30}--\eqref{32}, and then subtracting $\boldsymbol D^\varepsilon$, we obtain
		\begin{equation}\label{33}
			\|\widehat{\boldsymbol E}^\varepsilon\|_X
			+ \|\lambda\widehat{\boldsymbol u}_\Delta^{\varepsilon,2}\|_{(L^2(\Omega))^3}
			\le C\varepsilon^{1/2}(1 + |\lambda|)^p,
			\qquad \lambda\in\Gamma,
		\end{equation}
		where $\displaystyle p = \max\{p_F + \tfrac12, p_b + \tfrac52\}$.
		
Finally, subtracting \eqref{26} from \eqref{12}, we note that the bound
$\vert{}e^{\lambda(\theta)t}\vert{} \le \exp(\mu T - \mu\tau_0\sin\sigma\cosh\theta)$
on $[\tau_0,T]$ ensures that $(1 + \vert{}\lambda(\theta)\vert{})^p\vert{}\lambda'(\theta)\vert{}$
is integrable against $\vert{}e^{\lambda(\theta)t}\vert{}$ and justifies differentiating
the displacement integral under the integral sign. Applying \eqref{33}
therefore yields \eqref{28}.
	\end{proof}
	\section{The POD-HOMS numerical algorithm with multi-window graded hyperbolic contours}\label{sec:numerical_algorithm}
	
	\subsection{Multi-window graded hyperbolic contours}\label{subsec:time_windows}
	On a vertical Bromwich line, $|e^{\lambda t}|$ stays constant along the contour, whereas along a hyperbolic contour it decays rapidly in the tails so that a small node set covers all times in a window. Because the convergence rate of hyperbolic-contour quadrature depends on the endpoint ratio of the time interval \cite{ref:LopezLubichSchadle2008,ref:LopezPalenciaSchadle2006}, we partition $[t_{\min},t_{\max}]$ ($0<t_{\min}<t_{\max}$) into $N_w$ geometric windows with maximum ratio $\Lambda_{\max}>1$:
	\begin{equation*}
		N_w=\left\lceil\frac{\log(t_{\max}/t_{\min})}{\log\Lambda_{\max}}\right\rceil,
		\quad \Lambda=(t_{\max}/t_{\min})^{1/N_w},
		\quad W_w=[t_{\min}\Lambda^{w-1},t_{\min}\Lambda^w].
	\end{equation*}
	Given a fixed scaling parameter $\mu_0>0$, we adopt on $W_w=[t_w^a,t_w^b]$ the contour $\Gamma_w$ from \eqref{8} with $\mu_w=\mu_0/t_w^b$ and vertex $\lambda_w(0)=\mu_w(1-\sin\sigma)$. Since $\mu_w t\in[\mu_0/\Lambda,\mu_0]$, $e^{\lambda_w(\theta)t}$ has comparable vertex growth and tail decay across windows, permitting a common $\theta$-grid and parallel frequency solves.
	
	We truncate the contour at $|\theta|=\theta_{\max}$ with step $\Delta\theta=\theta_{\max}/M$. By conjugate symmetry ($\lambda_w(-\theta)=\overline{\lambda_w(\theta)}$) for real data, we solve only for $\theta\ge0$ and recombine both halves in \eqref{38} using
	\begin{equation}\label{34}
		\lambda_{w,k}=\lambda_w(k\Delta\theta),\qquad
		q_{w,k}=\frac{\Delta\theta}{\pi}\gamma_k\lambda_w'(k\Delta\theta),
		\qquad 0\le k\le M,
	\end{equation}
	with $\gamma_0=1/2$ and $\gamma_k=1$ for $k\ge1$.
	
	\subsection{Global affine POD method for the unit cell problems}\label{subsec:cell_pod}
	We use continuous piecewise linear elements on a shape-regular, conforming mesh $\mathcal T_{h_1}$ of $\mathcal Y$ with $h_1=\max_{E\in\mathcal T_{h_1}}\operatorname{diam}E$. Denote the scalar and vector bases by $\{\phi_i\}$ and $\{\boldsymbol v_i\}$, and the symmetric $\boldsymbol y$-gradient by $e_y$.
	By \eqref{ass:A2}, we partition $\mathcal{Y}$ into $P$ disjoint
	constituent subdomains $\{\mathcal{Y}_p\}_{p=1}^P$ on which all
	material coefficients are constant, with viscoelastic parameters
	$\tau_p\ge\tau_*$ and $\alpha_p\in[\alpha_*,\alpha^*]$.
	With $K=(K_{ij})$ and $C=(C_{ijkl})$ from Section~\ref{sec:multiscale}, we assemble
	\begin{equation*}
		[\mathbf K_c^\vartheta]_{ij}=\int_{\mathcal Y} K\nabla_y\phi_j\cdot\nabla_y\phi_i\,d\boldsymbol y,\qquad
		[\mathbf K_c^{(p)}]_{ij}=\int_{\mathcal Y_p} C e_y(\boldsymbol v_j):e_y(\boldsymbol v_i)\,d\boldsymbol y .
	\end{equation*}
	The frequency-independent thermal cell functions $M^p$ in \eqref{14} and $M^{pq}$ in \eqref{19} are solved once using $\mathbf K_c^\vartheta$. For the mechanical cell functions $\boldsymbol N^{kl},\boldsymbol R$ in \eqref{14} and $\boldsymbol N^{klp},\boldsymbol\Theta^p,\boldsymbol K^a$ in \eqref{18}, \eqref{20}, and \eqref{22}, the cell stiffness matrix admits the exact affine form
	\begin{equation}\label{35}
		\mathbf K_c^{\boldsymbol u}(\lambda)=
		\sum_{p=1}^P \Theta_p(\lambda)\mathbf K_c^{(p)},
		\qquad \Theta_p(\lambda)=1+(\lambda\tau_p)^{\alpha_p}.
	\end{equation}
	For $k,l,p,a=1,2,3$, we partition the frequency-dependent cell functions of Section~\ref{sec:multiscale} into 
	\begin{equation*}
		\mathcal A=\{\boldsymbol N^{kl},\boldsymbol R,\boldsymbol K^a\},
		\qquad
		\mathcal B=\{\boldsymbol N^{klp},\boldsymbol\Theta^p,\psi_\vartheta,G^{kl}\},
	\end{equation*}
	where $\mathcal A$ is forced directly by material data and $\mathcal B$ uses solutions of $\mathcal A$.
	
	At the training frequencies across all windows, we solve $\mathcal A$ at full order to generate full-order snapshots for $\mathcal B$, construct a separate global POD basis for each reduced cell function, and project $\mathbf K_c^{(p)}$ onto those bases. At each remaining frequency, reduced solutions of $\mathcal A$ yield the homogenized coefficients \eqref{15} and the loads of $\mathcal B$. In particular, because $\psi_\vartheta$ in \eqref{23} and $G^{kl}$ in \eqref{21} use the fixed matrix $\mathbf K_c^\vartheta$ and depend affinely on $\boldsymbol R$ and $\boldsymbol N^{kl}$, they are obtained directly by linear superposition from the reduced coordinates of $\boldsymbol R$ and $\boldsymbol N^{kl}$ without additional linear solves.
	
	\subsection{Residual-driven adaptive block POD for the homogenized equations}\label{subsec:macro_pod}
\begin{figure}[!ht]
		\centering
		\makebox[\linewidth][c]{%
			\hspace*{12mm}%
			\begin{tikzpicture}[
				x=8.15cm,y=1.01cm,font=\small,
				axisline/.style={->,black!60,line width=0.55pt},
				contourline/.style={line width=0.68pt},
				seed/.style={circle,draw=blue!65!black,fill=white,
					inner sep=0pt,minimum size=4.1pt,line width=0.75pt},
				addedU/.style={rectangle,draw=green!55!black,fill=white,
					inner sep=0pt,minimum size=6.0pt,line width=0.85pt},
				addedT/.style={rectangle,rotate=45,fill=red!75!black,draw=red!75!black,
					inner sep=0pt,minimum size=3.1pt,line width=0.3pt}
				]
				\draw[axisline] (-0.24,0) -- (1.10,0) node[right,text=black] (realAxisLabel) {$\mathrm{Re}\,\lambda$};
				\coordinate (realAxisTextLeft) at ([xshift=3pt]realAxisLabel.west);
				\begin{scope}[xshift=13mm]
					\draw[axisline] (0,0) -- (0,2.10) node[above,text=black] {$\mathrm{Im}\,\lambda$};
					\node[below left,inner sep=1pt,text=black] at (0,0) {$0$};
					\pgfmathsetmacro{\hcS}{sin(deg(0.50))}
					\pgfmathsetmacro{\hcC}{cos(deg(0.50))}
					\pgfmathsetmacro{\axisTheta}{ln(1/\hcS+sqrt(1/(\hcS*\hcS)-1))}
					\pgfmathsetmacro{\contourEnd}{\axisTheta+0.19}
					\def\horizontalScale{1.38}
					\def\windowRatio{1.31}
					\def\firstWindowWidth{0.025}
					\def\lastWindowPower{8}
					\def\lastWindowWidth{0.060}
					\def\windowY{-0.38}
					\def\hcX#1#2{\horizontalScale*#1*(1-\hcS*(exp(#2)+exp(-#2))/2)}
					\def\hcY#1#2{#1*\hcC*(exp(#2)-exp(-#2))/2}
					\draw[axisline] (0.035,\windowY) -- (-0.075,\windowY)
					node[left,inner sep=2pt,text=black] {$t$};
					\foreach \power/\idx/\hue/\windowWidth/\labelOffset in {
						0/1/black!80/\firstWindowWidth/0,1/2/teal!75!black/0.032/0.03,
						2/3/blue!65!black/0.038/0.08,3/4/violet!75!black/0.043/0.08,
						4/5/orange!75!black/0.046/0.03,
						\lastWindowPower/{N_w}/brown!85!black/\lastWindowWidth/0%
					} {
						\pgfmathsetmacro{\rr}{pow(\windowRatio,-\power)}
						\pgfmathsetmacro{\vertex}{\hcX{\rr}{0}}
						\draw[contourline,draw=\hue] plot[domain=0:\contourEnd,samples=55,variable=\th]
						({\hcX{\rr}{\th}},{\hcY{\rr}{\th}});
						\node[left,inner sep=2pt,text=black,font=\footnotesize] at
						({\hcX{\rr}{\contourEnd}},{\hcY{\rr}{\contourEnd}+\labelOffset})
						{$\Gamma_{\idx}$};
						\draw[\hue,opacity=0.67,line width=0.5pt,densely dotted]
						(\vertex,\windowY) -- (\vertex,0);
						\pgfmathsetmacro{\windowStart}{\vertex+\windowWidth}
						\draw[\hue,line width=1.15pt] (\vertex,\windowY) -- (\windowStart,\windowY);
						\draw[\hue,line width=0.5pt]
						(\vertex,-0.33) -- (\vertex,-0.43)
						(\windowStart,-0.33) -- (\windowStart,-0.43);
						\node[below,inner sep=1pt,text=black,font=\footnotesize]
						at ({(\windowStart+\vertex)/2},-0.43) {$W_{\idx}$};
					}
					\pgfmathsetmacro{\earliest}{\hcX{1}{0}+\firstWindowWidth}
					\pgfmathsetmacro{\latest}{\hcX{pow(\windowRatio,-\lastWindowPower)}{0}}
					\pgfmathsetmacro{\breakStart}{\earliest+0.057}
					\pgfmathsetmacro{\breakEnd}{\breakStart+0.032}
					\coordinate (timeLevel) at (0,\windowY);
					\coordinate (timeZero) at (realAxisTextLeft |- timeLevel);
					\draw[black!48] (\earliest,\windowY) -- (\breakStart,\windowY)
					(\breakEnd,\windowY) -- (timeZero);
					\draw[black!60,line width=0.45pt]
					({\breakStart+0.006},-0.43) -- ({\breakStart+0.014},-0.33)
					({\breakEnd-0.014},-0.43) -- ({\breakEnd-0.006},-0.33)
					([yshift=1.43pt]timeZero) -- ([yshift=-1.43pt]timeZero);
					\node[below,inner sep=1pt,text=black] at ([yshift=-1.43pt]timeZero) {$0$};
					\node[below right,inner sep=1pt,xshift=6pt,text=black] at (\earliest,-0.43) {$t_{\min}>0$};
					\node[below left,inner sep=1pt,xshift=-3pt,text=black] at (\latest,-0.43) {$t_{\max}$};
					\node[below,inner sep=1pt,text=black]
					at ({(\latest+\lastWindowWidth+\hcX{pow(\windowRatio,-4)}{0})/2},-0.43)
					{$\cdots$};
					\foreach \power/\th in {0/0.58,0/1.38,1/0.48,1/1.28,2/0.98,3/0.68,4/0.60,\lastWindowPower/0.64} {
						\pgfmathsetmacro{\rr}{pow(\windowRatio,-\power)}
						\node[seed] at ({\hcX{\rr}{\th}},{\hcY{\rr}{\th}}) {};
					}
					\foreach \power/\th in {2/1.45,4/1.37} {
						\pgfmathsetmacro{\rr}{pow(\windowRatio,-\power)}
						\node[addedU] at ({\hcX{\rr}{\th}},{\hcY{\rr}{\th}}) {};
					}
					\foreach \power/\th in {1/0.94,\lastWindowPower/1.47} {
						\pgfmathsetmacro{\rr}{pow(\windowRatio,-\power)}
						\node[addedT] at ({\hcX{\rr}{\th}},{\hcY{\rr}{\th}}) {};
					}
					\foreach \power/\th in {0/0.95,3/1.25} {
						\pgfmathsetmacro{\rr}{pow(\windowRatio,-\power)}
						\node[addedU] at ({\hcX{\rr}{\th}},{\hcY{\rr}{\th}}) {};
						\node[addedT] at ({\hcX{\rr}{\th}},{\hcY{\rr}{\th}}) {};
					}
				\end{scope}
				\coordinate (legX) at (0.76,0);
				\node[seed] at (legX |- 0,1.92) {};
				\node[anchor=west,text=black,font=\footnotesize] at ([xshift=5pt]legX |- 0,1.92) {Initial anchor};
				\node[addedU] at (legX |- 0,1.56) {};
				\node[anchor=west,text=black,font=\footnotesize] at ([xshift=5pt]legX |- 0,1.56) {Adaptive node ($\boldsymbol{u}$)};
				\node[addedT] at (legX |- 0,1.20) {};
				\node[anchor=west,text=black,font=\footnotesize] at ([xshift=5pt]legX |- 0,1.20) {Adaptive node ($T$)};
			\end{tikzpicture}%
		}
		\par\nointerlineskip
		\setlength{\abovecaptionskip}{3pt}
		\caption{Multi-window graded hyperbolic contours $\Gamma_w$ for contiguous windows $W_w$ with initial anchors  and adaptive macroscopic nodes for displacement, temperature, and coupled blocks.}
		\label{fig:pod_contour_sampling}
	\end{figure}
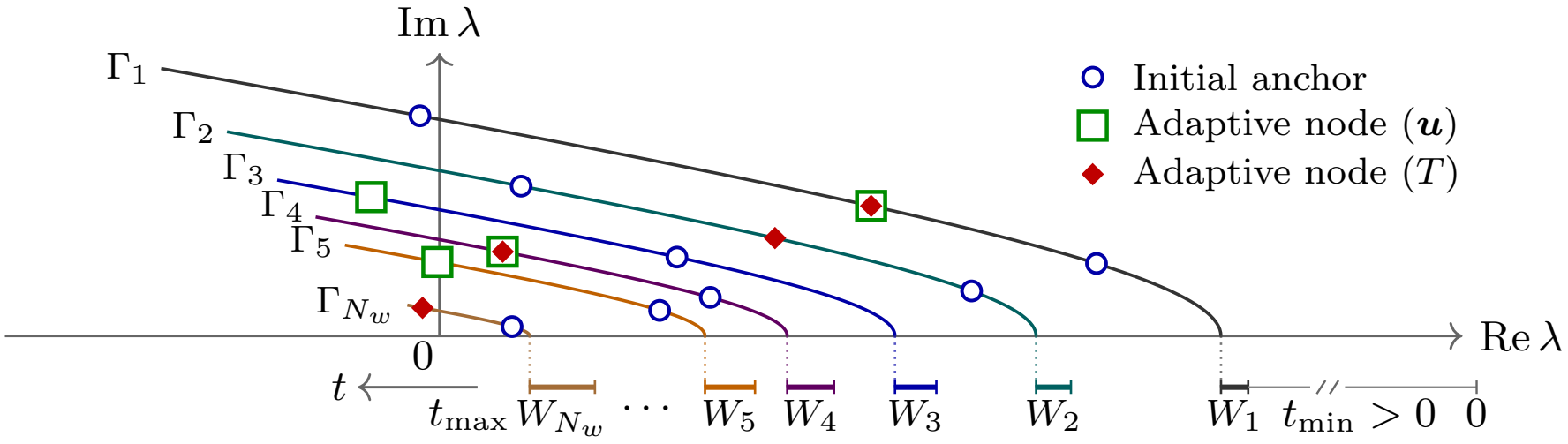

	We discretize $\Omega$ with a shape-regular, conforming finite element mesh $\mathcal T_{h_0}$ of mesh size $h_0=\max_{E\in\mathcal T_{h_0}}\operatorname{diam}E$. Figure~\ref{fig:pod_contour_sampling} shows the multi-window contours together with initial anchors and adaptively added nodes.
	
	We introduce a finite element lifting $\mathbf g(\lambda)$ of the prescribed Dirichlet data and decompose the discrete macroscopic solution as $\mathbf Z(\lambda)=\mathbf g(\lambda)+\mathring{\mathbf Z}(\lambda)$, where $\mathring{\mathbf Z}(\lambda)$ satisfies homogeneous Dirichlet boundary conditions. Eliminating the prescribed boundary components yields the lifted linear system $\mathbf A_H(\lambda)\mathring{\mathbf Z}(\lambda)=\mathbf h(\lambda)$, whose system matrix admits the exact affine form $\displaystyle\mathbf A_H(\lambda)=\sum_{\ell=1}^{Q}a_\ell(\lambda)\mathbf H_\ell$. The fixed matrices $\mathbf H_\ell$ are distributed evenly across MPI ranks, each assembling, projecting, and storing its assigned terms before a parallel sum combines the reduced matrices.
		
	Snapshot pools are initialized from lifted full-order solutions at $n$ initial anchors per window. Displacement and temperature snapshots are normalized separately, with their real and imaginary parts forming the snapshot columns. For each block $\alpha\in\{U,T\}$, we define the  $H^1$-weighted inner product
	\begin{equation}\label{36}
		(v,z)_{\mathrm{POD},\alpha}=L_c^{-2}(v,z)_{L^2(\Omega)}
		+(\nabla v,\nabla z)_{L^2(\Omega)},
	\end{equation}
	where $L_c$ is the characteristic domain length. Using \eqref{36} to form the snapshot Gram matrix and reorthogonalize the basis ensures that the resulting POD modes accurately approximate both the macroscopic fields and their spatial gradients required for the HOMS asymptotic expansion \eqref{13}. After discarding directions with negligible eigenvalues or reorthogonalized $(\cdot,\cdot)_{\mathrm{POD},\alpha}$-norm, a cumulative energy criterion selects the real bases $\mathbf V_U$ and $\mathbf V_T$ of dimensions $r_U$ and $r_T$, respectively. Setting $\mathbf V=\operatorname{diag}(\mathbf V_U,\mathbf V_T)$, we solve at each non-training node $\lambda_{w,k}$:
	\begin{equation*}
		\bigg(\sum_{\ell=1}^Q a_\ell(\lambda_{w,k})\mathbf V^\top\mathbf H_\ell\mathbf V\bigg)
		\mathbf c_{w,k}=\mathbf V^\top\mathbf h_{w,k},\qquad
		\mathbf h_{w,k}=\mathbf h(\lambda_{w,k}),
	\end{equation*}
	giving the reduced macroscopic solution $\widetilde{\mathbf Z}_{w,k}=\mathbf g(\lambda_{w,k})+\mathbf V\mathbf c_{w,k}$.
	
	To certify $\widetilde{\mathbf Z}_{w,k}$, we form the full-order residual $\mathbf r_{w,k}=\mathbf h_{w,k}-\mathbf A_H(\lambda_{w,k})\mathbf V\mathbf c_{w,k}$, with block entries $\mathbf r_{\alpha,w,k}$ and $\mathbf h_{\alpha,w,k}$, and define the contour-weighted block indicator
\begin{equation*}
	\begin{gathered}
		\eta_{\alpha,w,k}=
		\frac{\omega_{w,k}}{\max_{0\le j\le M}\omega_{w,j}}\,
		\frac{\|\mathbf r_{\alpha,w,k}\|_2}{s_{\alpha,w,k}}, \\[3pt]
		\omega_{w,k}=|q_{w,k}|\max_{t\in W_w}e^{t\operatorname{Re}\lambda_{w,k}},
		\qquad
		s_{\alpha,w,k}=\max\bigl(\|\mathbf h_{\alpha,w,k}\|_2,s_{\alpha,\min}\bigr),
	\end{gathered}
\end{equation*}
where $s_{\alpha,\min}>0$ is a normalization floor for each block.
	
	Window $W_w$ is enriched whenever any non-training block indicator exceeds $\tau_{\mathrm{res}}$. First, modes excluded solely by the energy criterion are restored from the existing pools, and reduced matrices, solutions, and indicators are updated. If any indicator still exceeds $\tau_{\mathrm{res}}$, up to $n_{\mathrm{add}}$ distinct frequencies are added per batch: when both blocks exceed $\tau_{\mathrm{res}}$, each gets priority at its worst node, and remaining slots follow descending $\max_{\alpha}\eta_{\alpha,w,k}>\tau_{\mathrm{res}}$. At each admitted node, blocks with $\eta_{\alpha,w,k}>\tau_{\mathrm{sel}}=\kappa\tau_{\mathrm{res}}$ ($0<\kappa<1$) are flagged. A single flagged block is solved using the reduced solution of the other field in its coupling term, whereas two flagged blocks trigger a coupled solve. New snapshots are appended, affected bases and projected matrices are updated, and both indicators are rechecked.
	
	\subsection{Frequency-domain HOMS asymptotic expansion and inversion}\label{subsec:homs_assembly}
	We denote by $\mathcal D_{h_0}$ the discrete recovery operator for the first- and second-order macroscopic spatial derivatives needed in \eqref{13}. After each basis update, $\mathcal D_{h_0}\mathbf V$ is computed elementwise and stored, so at each reduced node $\lambda_{w,k}$,
	\begin{equation}\label{37}
		\mathcal D_{h_0}(\widetilde{\mathbf Z}_{w,k})
		=\mathcal D_{h_0}\mathbf g(\lambda_{w,k})
		+(\mathcal D_{h_0}\mathbf V)\mathbf c_{w,k}.
	\end{equation}
	Substituting the macroscopic fields, recovered derivatives \eqref{37}, and cell correctors at $\lambda_{w,k}$ into \eqref{13} yields $\widehat{\boldsymbol Z}^{\varepsilon,m}(\boldsymbol x,\lambda_{w,k})$ ($m=0,1,2$, with $\widehat{\boldsymbol Z}^{\varepsilon,0}=\widehat{\boldsymbol Z}^0$). Time-domain fields for any $t\in W_w$ are then recovered via
	\begin{equation}\label{38}
		\boldsymbol Z_M^{\varepsilon,m}(\boldsymbol x,t)=
		\operatorname{Im}\sum_{k=0}^M q_{w,k}e^{\lambda_{w,k}t}
		\widehat{\boldsymbol Z}^{\varepsilon,m}(\boldsymbol x,\lambda_{w,k}),
		\qquad m=0,1,2,\quad t\in W_w,
	\end{equation}
	reusing $\widehat{\boldsymbol Z}^{\varepsilon,m}(\boldsymbol x,\lambda_{w,k})$ and $q_{w,k}$ across all output times in $W_w$.
	
	\section{Error estimation for the POD-HOMS algorithm}\label{sec:error_pod_homs}
	We now bound the fully discrete error of the time-domain macroscopic homogenized solution on each window $W_w$, combining cell and macroscopic finite element errors, two-level POD perturbations, and contour quadrature errors.
	
	On a shape-regular mesh $\mathcal T_{h_1}$ of $\mathcal Y$ fitted to the interfaces of the constituent subdomains
	$\{\mathcal{Y}_p\}_{p=1}^P$, denote by $V_{\mathrm{per},h_1}\subset V_{\mathrm{per}}$ the periodic zero-mean piecewise linear finite element space, and define the piecewise Sobolev space $H_{\mathrm{pw}}^{1+s}(\mathcal Y):=\{v\in H^1(\mathcal Y): v|_{\mathcal Y_p}\in H^{1+s}(\mathcal Y_p),\ p=1,\dots,P\}$.
	\begin{lemma}\label{lem:num-cell}
		Let $\chi\in\{\boldsymbol N^{kl},M^p,\boldsymbol R\}$ and let $\chi_{h_1}$ be its finite element approximation on $\mathcal T_{h_1}$. If $\chi\in H_{\mathrm{pw}}^{1+s}(\mathcal Y)$ for some $0<s\le1$ on the truncated contours \eqref{8}, then
		\begin{equation}\label{39}
			\|\chi-\chi_{h_1}\|_{H^1(\mathcal Y)}
			\le C h_1^s\|\chi\|_{H_{\mathrm{pw}}^{1+s}(\mathcal Y)},
			\qquad
			\|v\|_{H_{\mathrm{pw}}^{1+s}(\mathcal Y)}^2
			:=\sum_{p=1}^P\|v\|_{H^{1+s}(\mathcal Y_p)}^2,
		\end{equation}
		where $C$ is independent of $h_1$ and of the frequency on the truncated contours.
	\end{lemma}
	\begin{proof}
		For $M^p$ in \eqref{14}, coercivity and continuity follow from \eqref{ass:A1} and the periodic Poincar\'e inequality. For $\chi\in\{\boldsymbol N^{kl},\boldsymbol R\}$ in \eqref{14}, let $a_\lambda(\boldsymbol u,\boldsymbol v)$ denote the associated sesquilinear form on $V_{\mathrm{per}}$. Write
		$\lambda=r e^{i\varphi}$ with $|\varphi|<\pi$ on the contours, and set $\beta=\alpha^*\varphi/2$. By \eqref{ass:A2} and \eqref{35},
		\[
		\operatorname{Re}\bigl(e^{-i\beta}\Theta_p(\lambda)\bigr)
		=\cos\beta+(\tau_p r)^{\alpha_p}
		\cos(\alpha_p\varphi-\beta)
		\ge \cos\!\left(\frac{\alpha^*\pi}{2}\right).
		\]
		Since $\alpha^*<1$, \eqref{ass:A1} and the periodic Korn and Poincar\'e inequalities give uniform coercivity of $e^{-i\beta}a_\lambda(\boldsymbol u,\boldsymbol v)$ on $V_{\mathrm{per}}$. Moreover, $\Theta_p(\lambda)$ is uniformly bounded on the truncated contours, so $e^{-i\beta}a_\lambda(\boldsymbol u,\boldsymbol v)$ is also uniformly continuous on $V_{\mathrm{per}}$. C\'ea's lemma and standard finite element approximation estimates on $\mathcal T_{h_1}$
		then yield \eqref{39}.
	\end{proof}
	\begin{lemma}\label{lem:num-coeff}
		Let $\mathcal A^H=(\widetilde C^H,K^H,B^H,b^H,\widehat S)$, and let $\mathcal A^{H,h_1}$ be obtained from \eqref{15} by replacing the cell functions with their finite element approximations. Under the assumptions of Lemma~\ref{lem:num-cell},
		\begin{equation}\label{40}
			\|\mathcal A^{H,h_1}-\mathcal A^H\|
			\le C h_1^{2s}
			\bigg(
			\sum_{\chi\in\{\boldsymbol N^{kl},M^p,\boldsymbol R\}}
			\|\chi\|_{H_{\mathrm{pw}}^{1+s}(\mathcal Y)}
			\bigg)^2,
		\end{equation}
		where $\|\cdot\|$ denotes the Euclidean norm over all tensor and
		scalar entries, and $C$ is
		independent of $h_1$ and of the frequency on the truncated contours.
	\end{lemma}
	\begin{proof}
		For two cell functions $\chi_i$ and $\chi_j$ associated with the same
		symmetric bilinear cell form $a$, let $L_i$ be the load of $\chi_i$
		and set $e_i=\chi_{i,h_1}-\chi_i$. By symmetry and Galerkin orthogonality, \(-L_i(e_j)=-a(\chi_i,e_j)=a(e_i,e_j).\)
		Each coefficient difference in \eqref{15} has this form up to a
		sign and a fixed factor. The boundedness of $a$ and
		Lemma~\ref{lem:num-cell} give \eqref{40}.
	\end{proof}
	Set $Z=\widehat{\boldsymbol Z}^0$, and write $a_H$ and $F_H$ for the weak form and load of \eqref{16}, with the thermal equation divided by $T_{\mathrm{ref}}$. Denote by $a_{H,h_1}$ the form obtained by replacing $\mathcal A^H$ with $\mathcal A^{H,h_1}$ in $a_H$. On $\mathcal T_{h_0}$, we take $V_{h_0}\subset V$ to be the conforming finite element test space of degree $p$. With the Dirichlet lifting
	$g=(\widehat{\bar{\boldsymbol u}},0)$, the macroscopic homogenized finite element problem is
	\begin{equation}\label{41}
		Z_h\in g+V_{h_0},\qquad
		a_{H,h_1}(Z_h,v_h)=F_H(v_h)
		\quad\forall v_h\in V_{h_0}.
	\end{equation}
	
	\begin{lemma}\label{thm:num-macro}
		Under the assumptions of Lemma~\ref{lem:num-cell}, suppose that the
		truncated contours satisfy \eqref{9} with a common $R\ge1$ for
		the original coupled multiscale equations and the macroscopic
		homogenized equations. If $h_1$ is sufficiently small and
		$Z\in (H^{1+q}(\Omega))^3\times H^{1+q}(\Omega)$ for some $0<q\le p$,
		then \eqref{41} has a unique solution and
		\begin{equation}\label{42}
			\|Z-Z_h\|_X
			\le C\bigg(
			h_0^q\|Z\|_{H^{1+q}(\Omega)}
			+h_1^{2s}
			\Big(
			\sum_{\chi\in\{\boldsymbol N^{kl},M^p,\boldsymbol R\}}
			\|\chi\|_{H_{\mathrm{pw}}^{1+s}(\mathcal Y)}
			\Big)^2\|Z\|_X
			\bigg),
		\end{equation}
		where $C$ is independent of $h_0$, $h_1$, and the frequency on the
		truncated contours.
	\end{lemma}
	
	\begin{proof}
		For $W=(\boldsymbol u,\vartheta)\in V$, set
		\[
		\boldsymbol w=\boldsymbol N^{kl}e_{kl}(\boldsymbol u)
		-\boldsymbol R\,\vartheta,\qquad
		E=e(\boldsymbol u)+e_y(\boldsymbol w),\qquad
		d_E=\int_{\Omega\times\mathcal Y} B:E\,\overline{\vartheta}\,dx\,dy.
		\]
		By the periodicity of $\boldsymbol w$ and $|\mathcal Y|=1$, we have $\displaystyle\int_{\mathcal Y}E\,dy=e(\boldsymbol u)$. Together with \eqref{ass:A2} and the Cauchy--Schwarz inequality, this gives
		\[
		\|e(\boldsymbol u)\|_{L^2(\Omega)}\le\|E\|_{L^2(\Omega\times\mathcal Y)},
		\qquad
		|d_E|\le C\|E\|_{L^2(\Omega\times\mathcal Y)}\|\vartheta\|_{L^2(\Omega)}.
		\]
		Furthermore, \eqref{17} yields $\displaystyle\int_{\mathcal Y}(\widetilde C E-B\vartheta):e_y(\overline{\boldsymbol w})\,dy=0$.
		Combining this identity with \eqref{15}, we obtain
		\begin{equation*}
			\begin{aligned}
				a_H\bigl(W,(\boldsymbol u,0)\bigr)
				&=\lambda^2\langle\rho\rangle\|\boldsymbol u\|_{L^2(\Omega)}^2
				+\int_{\Omega\times\mathcal Y}\widetilde C E:\overline E\,dx\,dy
				-\overline{d_E},\\
				a_H\bigl(W,(0,\vartheta)\bigr)
				&=\frac{\lambda\langle\rho c\rangle}{T_{\mathrm{ref}}}
				\|\vartheta\|_{L^2(\Omega)}^2
				+\frac{1}{T_{\mathrm{ref}}}
				\int_\Omega K^H\nabla\vartheta\cdot\nabla\overline{\vartheta}\,dx
				+\lambda d_E,
			\end{aligned}
		\end{equation*}
		where $\displaystyle\langle\rho c\rangle = \int_{\mathcal{Y}}\rho c\,d\boldsymbol{y}$.
		
		Moreover, for $\xi\in\mathbb C^3$ and $m_\xi=M^p\xi_p$, the cell equation for $M^p$ in \eqref{14} together with \eqref{15} and \eqref{ass:A1} gives $\displaystyle(K^H\xi)\cdot\overline{\xi}=\int_{\mathcal Y}K(\xi+\nabla_y m_\xi)\cdot\overline{(\xi+\nabla_y m_\xi)}\,dy\ge \gamma_0|\xi|^2$, so that $K^H$ is uniformly elliptic.
		
		Taking a common $R\ge1$ sufficiently large, define the scaling operator $D_\lambda:V\to V$ for $\lambda=re^{i\varphi}$ by
		\[
		D_\lambda(\boldsymbol u,\vartheta)
		:=
		\begin{cases}
			(\lambda\boldsymbol u,\,\vartheta), & r\le R,\\[2pt]
			\bigl(e^{i(2+\alpha_*)\varphi/2}\boldsymbol u,\,
			r^{-1}e^{i\varphi/2}\vartheta\bigr), & r>R.
		\end{cases}
		\]
		With $E$ in place of $e(\boldsymbol z)$, applying
		Lemmas~\ref{lem:right-half-plane} and~\ref{lem:2.3} yields \(		\operatorname{Re}a_H(W,D_\lambda W)\ge c_0\|W\|_X^2,
		\  \forall\,W\in V,\)
		with a uniform constant $c_0>0$ on the truncated contours. Moreover, $D_\lambda$ is uniformly bounded and invertible on the truncated contours and preserves $V_{h_0}$, and
		\begin{equation}\label{43}
			|(a_H-a_{H,h_1})(W,v)|
			\le C\|\mathcal A^{H,h_1}-\mathcal A^H\|\,
			\|W\|_X\|v\|_X,\qquad W\in X,\quad v\in V.
		\end{equation}
		By Lemma~\ref{lem:num-coeff}, $\|\mathcal A^{H,h_1}-\mathcal A^H\|$
		is sufficiently small for sufficiently small $h_1$, and hence $a_{H,h_1}$
		remains uniformly coercive under $D_\lambda$, and
		\eqref{41} is uniquely solvable by the Lax--Milgram
		theorem.
		
		Choose a finite element interpolant $I_{h_0}Z\in g+V_{h_0}$ such that \(\|Z-I_{h_0}Z\|_X\le Ch_0^q\|Z\|_{H^{1+q}(\Omega)},\)
		and set $e_h=Z_h-I_{h_0}Z\in V_{h_0}$. Since $V_{h_0}\subset V$, subtracting $a_H(Z,v_h)=F_H(v_h)$ from \eqref{41} gives $a_{H,h_1}(Z_h,v_h)=a_H(Z,v_h)$. Taking $v_h=D_\lambda e_h\in V_{h_0}$, we obtain $a_{H,h_1}(e_h,v_h)=(a_H-a_{H,h_1})(Z,v_h)+a_{H,h_1}(Z-I_{h_0}Z,v_h)$. Using the coercivity and boundedness of $a_{H,h_1}$ under $D_\lambda$ together with \eqref{43}, we obtain $\|e_h\|_X\le C\bigl(\|\mathcal A^{H,h_1}-\mathcal A^H\|\,\|Z\|_X+\|Z-I_{h_0}Z\|_X\bigr)$.
		Combining the triangle inequality with \eqref{40} gives
		\eqref{42}.
	\end{proof}
	
	At a contour node, let $\widetilde Z_h\in g+V_{h_0}$ be the macroscopic POD approximation, and let $a_{H,h_1}^{\mathrm{POD}}$ be obtained from $a_H$ by replacing $\mathcal A^H$ with the homogenized parameters computed from \eqref{15} using the POD approximations $\widetilde\chi_{h_1}\in V_{\mathrm{per},h_1}$ of $\chi\in\{\boldsymbol N^{kl},\boldsymbol R\}$. Denote by $L_\chi$ the load functional of $\chi$ in \eqref{14}, and define the residuals
	\[
	\begin{aligned}
		\mathfrak r_\chi(\boldsymbol v_{h_1})
		&=L_\chi(\boldsymbol v_{h_1})
		-a_\lambda(\widetilde\chi_{h_1},\boldsymbol v_{h_1}),
		&&\quad \boldsymbol v_{h_1}\in V_{\mathrm{per},h_1},\\
		\mathfrak r_H(v_h)
		&=F_H(v_h)
		-a_{H,h_1}^{\mathrm{POD}}(\widetilde Z_h,v_h),
		&&\quad v_h\in V_{h_0},
	\end{aligned}
	\]
	and $\displaystyle r_c=\sum_{\chi\in\{\boldsymbol N^{kl},\boldsymbol R\}} \|\mathfrak r_\chi\|_{V_{\mathrm{per},h_1}'}$.
	
	\begingroup
	\setlength{\abovedisplayskip}{3pt plus 1pt minus 1pt}
	\setlength{\belowdisplayskip}{3pt plus 1pt minus 1pt}
	\setlength{\abovedisplayshortskip}{3pt plus 1pt minus 1pt}
	\setlength{\belowdisplayshortskip}{3pt plus 1pt minus 1pt}
	\begin{lemma}\label{lem:num-pod}
		Under the assumptions of Lemma~\ref{thm:num-macro}, we have
		\begin{equation}\label{44}
			\|Z_h-\widetilde Z_h\|_X
			\le C\left(
			\|\mathfrak r_H\|_{V_{h_0}'}
			+r_c\|\widetilde Z_h-g\|_X
			\right),
		\end{equation}
		where $C$ is independent of $h_0$, $h_1$, and the frequency on the
		truncated contours.
	\end{lemma}
	
	\begin{proof}
		By the uniform coercivity of $e^{-i\beta}a_\lambda$ in the proof of Lemma~\ref{lem:num-cell}, $\|\chi_{h_1}-\widetilde\chi_{h_1}\|_{H^1(\mathcal Y)} \le C\|\mathfrak r_\chi\|_{V_{\mathrm{per},h_1}'}$ for $\chi\in\{\boldsymbol N^{kl},\boldsymbol R\}$. Since the macroscopic homogenized parameters in \eqref{15} depend affinely on the cell solutions, applying the Cauchy--Schwarz inequality on the truncated contours yields
		\begin{equation}\label{45}
			|(a_{H,h_1}^{\mathrm{POD}}-a_{H,h_1})(W,v_h)|
			\le Cr_c\|W\|_X\|v_h\|_X,
			\qquad W\in X,\quad v_h\in V_{h_0}.
		\end{equation}
		Subtracting $\mathfrak r_H(v_h)$
		from \eqref{41} gives $a_{H,h_1}(Z_h-\widetilde Z_h,v_h)=\mathfrak r_H(v_h)+(a_{H,h_1}^{\mathrm{POD}}-a_{H,h_1})(\widetilde Z_h-g,v_h)$.
		Since $Z_h-\widetilde Z_h\in V_{h_0}$, taking
		$v_h=D_\lambda(Z_h-\widetilde Z_h)\in V_{h_0}$ and applying the
		uniform coercivity of $a_{H,h_1}$ and boundedness of $D_\lambda$ from
		Lemma~\ref{thm:num-macro} together with \eqref{45} yield
		\[
		\begin{aligned}
			c\|Z_h-\widetilde Z_h\|_X^2
			&\le \operatorname{Re}a_{H,h_1}(Z_h-\widetilde Z_h,v_h)\le |\mathfrak r_H(v_h)|
			+\bigl|(a_{H,h_1}^{\mathrm{POD}}-a_{H,h_1})(\widetilde Z_h-g,v_h)\bigr|\\
			&\le C\bigl(\|\mathfrak r_H\|_{V_{h_0}'}
			+r_c\|\widetilde Z_h-g\|_X\bigr)\|Z_h-\widetilde Z_h\|_X,
		\end{aligned}
		\]
		which gives \eqref{44}.
	\end{proof}
Define $Z^0(t)$ as the inverse Laplace transform of $Z(\lambda)$ and the discrete quadrature $\displaystyle Z_{M,\mathrm{POD}}^0(t)=\operatorname{Im}\sum_{k=0}^{M}q_{w,k}e^{\lambda_{w,k}t}\widetilde Z_h(\lambda_{w,k})$ as the quadrature \eqref{38} with nodal values $\widetilde Z_h(\lambda_{w,k})$. Denote the right-hand sides of \eqref{42} and \eqref{44} by $\mathcal E_{\mathrm{FE}}(\lambda)$ and $\mathcal E_{\mathrm{POD}}(\lambda)$, respectively.
	
	\begin{theorem}\label{thm:num-total}
		Under the assumptions of Lemma~\ref{thm:num-macro}, suppose that the exact inversion can be performed on $\Gamma_w$ and that $Z$ extends holomorphically with polynomial growth in $X$ to the image under $\lambda_w$ of the strip $|\operatorname{Im}\zeta|<d_w$, for some
		$0<d_w<\min\{\sigma,\pi/2-\sigma\}$. Then, for $t\in W_w$,
	\begin{equation}\label{46}
		\begin{aligned}
			&\|Z^0(t)-Z_{M,\mathrm{POD}}^0(t)\|_X
			\le C_w\left(
			\frac{1}{e^{2\pi d_w/\Delta\theta}-1}
			+e^{-c_w e^{\theta_{\max}}}
			\right) \\[3pt]
			&\qquad +\sum_{k=0}^{M}|q_{w,k}|e^{t\operatorname{Re}\lambda_{w,k}}
			\bigl(\mathcal E_{\mathrm{FE}}(\lambda_{w,k})
			+\mathcal E_{\mathrm{POD}}(\lambda_{w,k})\bigr),
			\qquad C_w,c_w>0.
		\end{aligned}
	\end{equation}
	\end{theorem}
	\begin{proof}
			Set $\displaystyle g_t(\theta):=\frac{1}{2\pi i}e^{\lambda_w(\theta)t}Z(\lambda_w(\theta))\lambda_w'(\theta)$, so that $\displaystyle Z^0(t)=\int_{-\infty}^{\infty}g_t(\theta)\,d\theta$. By conjugate symmetry ($\lambda_w(-\theta)=\overline{\lambda_w(\theta)}$, $Z(\overline\lambda)=\overline{Z(\lambda)}$) and \eqref{34}, the exact-nodal quadrature sum satisfies
		\[
		Z_M^0(t):=\operatorname{Im}\sum_{k=0}^{M}q_{w,k}e^{\lambda_{w,k}t}Z(\lambda_{w,k})
		=\Delta\theta\sum_{k=-M}^{M}g_t(k\Delta\theta).
		\]
		The triangle inequality then gives
		\[
		\begin{aligned}
			&\|Z^0(t)-Z_{M,\mathrm{POD}}^0(t)\|_X
			\le \left\|\int_{-\infty}^{\infty}g_t(\theta)\,d\theta
			-\Delta\theta\sum_{k=-\infty}^{\infty}g_t(k\Delta\theta)\right\|_X\\
			&\qquad +\Delta\theta\sum_{|k|>M}\|g_t(k\Delta\theta)\|_X
			+\|Z_M^0(t)-Z_{M,\mathrm{POD}}^0(t)\|_X
			=:I_1+I_2+I_3.
		\end{aligned}
		\]
		For $\zeta=\theta+i\eta$ with $|\eta|<d_w<\min\{\sigma,\pi/2-\sigma\}$, we have
		$\operatorname{Re}\lambda_w(\zeta)=\mu_w\bigl(1-\sin(\sigma+\eta)\cosh\theta\bigr)$
		with $\sin(\sigma+\eta)\ge\sin(\sigma-d_w)>0$. Since
		$t\mu_w\in[\mu_0/\Lambda,\mu_0]$ on $W_w$ and $Z$ has polynomial growth in $X$,
		there exist constants $C,c_w>0$ such that $\|g_t(\theta+i\eta)\|_X\le Ce^{-2c_w\cosh\theta}\le Ce^{-c_w e^{|\theta|}}$ for $|\eta|<d_w$.
		Consequently, $\|g_t(\theta+i\eta)\|_X\to0$ uniformly as $|\theta|\to\infty$, and $\displaystyle\sup_{|\eta|<d_w}\int_{-\infty}^{\infty}\|g_t(\theta+i\eta)\|_X\,d\theta<\infty$. Applying \cite[Theorem~5.1]{ref:TrefethenWeideman2014} gives $I_1\le C_w/(e^{2\pi d_w/\Delta\theta}-1)$.
		
		Since $e^{-c_w e^\theta}$ is
		decreasing on $[0,\infty)$ and $M\Delta\theta=\theta_{\max}$,
		\[
		I_2
		\le 2C\Delta\theta\sum_{k=M+1}^{\infty}e^{-c_w e^{k\Delta\theta}}
		\le 2C\int_{\theta_{\max}}^{\infty}e^{-c_w e^\theta}\,d\theta
		\le \frac{2C}{c_w}e^{-c_w e^{\theta_{\max}}}.
		\]
		 Finally, by
		$\|\operatorname{Im}v\|_X\le\|v\|_X$, \eqref{42}, and
		\eqref{44},
		\[
		\begin{aligned}
			I_3
			&\le \sum_{k=0}^{M}|q_{w,k}|e^{t\operatorname{Re}\lambda_{w,k}}
			\bigl(\|Z(\lambda_{w,k})-Z_h(\lambda_{w,k})\|_X
			+\|Z_h(\lambda_{w,k})-\widetilde Z_h(\lambda_{w,k})\|_X\bigr)\\
			&\le \sum_{k=0}^{M}|q_{w,k}|e^{t\operatorname{Re}\lambda_{w,k}}
			\bigl(\mathcal E_{\mathrm{FE}}(\lambda_{w,k})
			+\mathcal E_{\mathrm{POD}}(\lambda_{w,k})\bigr),
		\end{aligned}
		\]
		which yields \eqref{46}.
	\end{proof}
	\endgroup

	\begingroup
	\emergencystretch=1.2em
	\setlength{\textfloatsep}{8pt plus 2pt minus 2pt}
	\setlength{\intextsep}{7pt plus 2pt minus 2pt}
	\setlength{\floatsep}{7pt plus 2pt minus 2pt}
	\section{Numerical experiments}\label{sec:numerical_examples}
	We perform two 3D experiments in FreeFem++ on a Linux workstation with dual Intel Xeon Silver 4310 CPUs (2.10~GHz, 48 threads) and 125~GiB RAM. Since analytical solutions are unavailable, Example~1 uses fine-mesh DNS reference fields $(\boldsymbol{u}_{\mathrm{DNS}}^\varepsilon, T_{\mathrm{DNS}}^\varepsilon)$ computed via the Newmark method and graded L1 Caputo scheme \cite{ref:41,ref:Kelly2026Graded}. 	Denoting the macroscopic homogenized solution $(\boldsymbol{u}^0,T^0)$, the LOMS solution $(\boldsymbol{u}^{\varepsilon,1},T^{\varepsilon,1})$, and the HOMS solution $(\boldsymbol{u}_{\mathrm{HOMS}}^{\varepsilon,2},T_{\mathrm{HOMS}}^{\varepsilon,2})$ by $(\boldsymbol{u}^{(m)},T^{(m)})$ for $m=0,1,2$, respectively, we define the relative $L^2$ and $H^1$-seminorm errors:
	\begin{equation}\label{47}
		\begin{aligned}
			\mathrm{Uerr}m &= \frac{\|\boldsymbol{u}_{\mathrm{DNS}}^\varepsilon - \boldsymbol{u}^{(m)}\|_{(L^2(\Omega))^3}}{\|\boldsymbol{u}_{\mathrm{DNS}}^\varepsilon\|_{(L^2(\Omega))^3}}, &
			\mathrm{UErr}m &= \frac{|\boldsymbol{u}_{\mathrm{DNS}}^\varepsilon - \boldsymbol{u}^{(m)}|_{(H^1(\Omega))^3}}{|\boldsymbol{u}_{\mathrm{DNS}}^\varepsilon|_{(H^1(\Omega))^3}}, \\[2pt]
			\mathrm{Terr}m &= \frac{\|T_{\mathrm{DNS}}^\varepsilon - T^{(m)}\|_{L^2(\Omega)}}{\|T_{\mathrm{DNS}}^\varepsilon\|_{L^2(\Omega)}}, &
			\mathrm{TErr}m &= \frac{|T_{\mathrm{DNS}}^\varepsilon - T^{(m)}|_{H^1(\Omega)}}{|T_{\mathrm{DNS}}^\varepsilon|_{H^1(\Omega)}}.
		\end{aligned}
	\end{equation}
	Replacing $(\boldsymbol{u}^{(m)},T^{(m)})$ in \eqref{47} by the POD-HOMS solution $(\boldsymbol{u}_{\mathrm{POD}}^{\varepsilon,2},T_{\mathrm{POD}}^{\varepsilon,2})$ defines the corresponding relative $L^2$ and $H^1$-seminorm errors UPerr2 and UPErr2 for displacement, and TPerr2 and TPErr2 for temperature.
	
	\subsection{Example~1: Validation of the POD-HOMS method}\label{subsec:validations}
	Example~1 considers a 3D three-component core--shell microsphere composite $\Omega = [0,1.5]^3\text{ mm}^3$ formed by $125$ PUCs of size $\varepsilon = 0.30\text{ mm}$, with a centered spherical core and intermediate shell embedded in a matrix. The whole domain $\Omega$ and PUC $\mathcal{Y}$ are displayed in Figure~\ref{fig:exp2_struct}. Additionally, the material parameters of the matrix, shell, and core of this composite material are detailed in Table~\ref{tab:mat_exp}. 
	\begin{figure}[!ht]
		\centering
		\begin{tikzpicture}
			\node[inner sep=0pt] (img) {\includegraphics[width=0.66\textwidth,trim=55 22 72 22,clip]{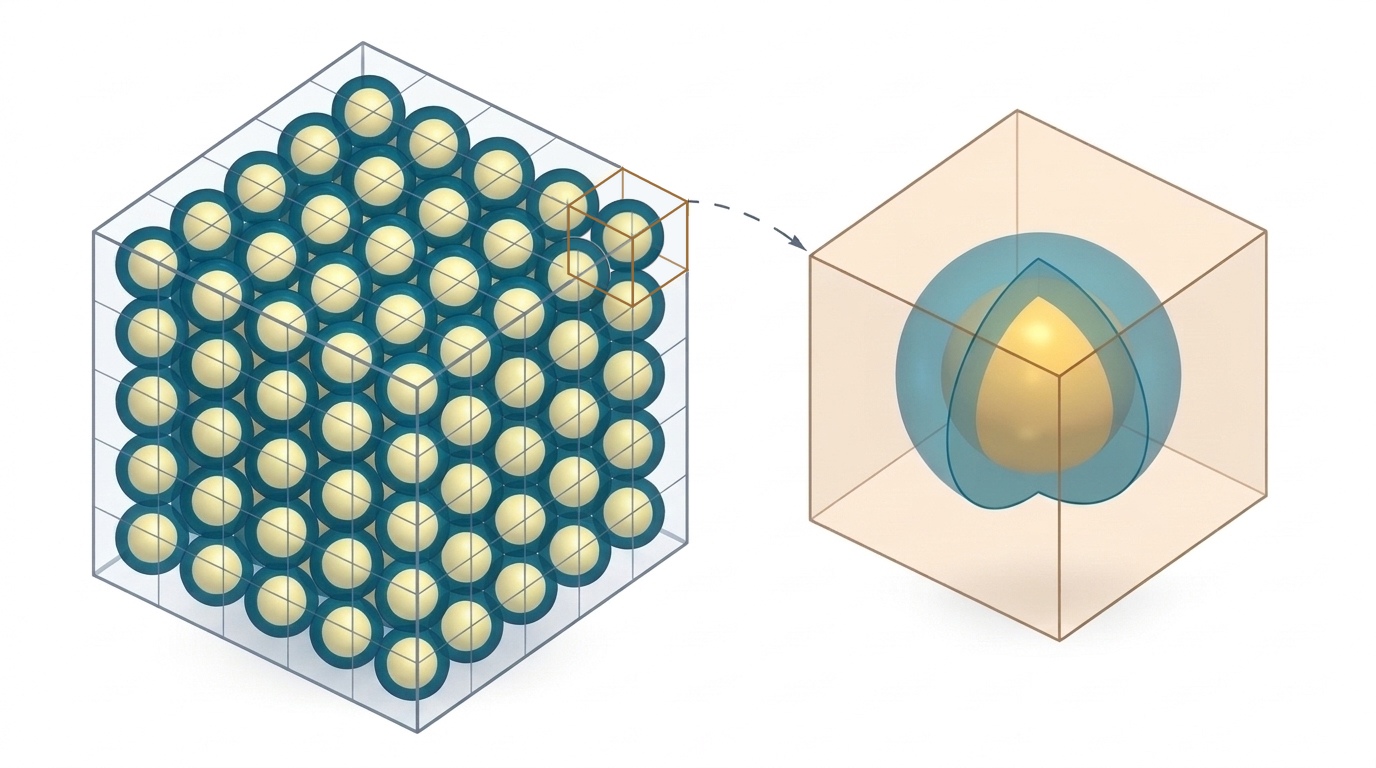}};
			\node[font=\footnotesize] at ([xshift=-0.160\textwidth,yshift=-5pt]img.south) {(a)};
			\node[font=\footnotesize] at ([xshift=0.193\textwidth,yshift=-5pt]img.south) {(b)};
		\end{tikzpicture}
		\setlength{\abovecaptionskip}{1pt}
		\caption{(a) The 3D composite material $\Omega$, (b) PUC $\mathcal{Y}$.}
		\label{fig:exp2_struct}
	\end{figure}
	
\begin{table}[!ht]
	\footnotesize
	\caption{Constituent material parameters of the composite material in  Examples~1 and~2.}
	\label{tab:mat_exp}
	\centering
	\begin{tabular}{lcc}
		\hline
		& Example 1 & Example 2 \\
		\cline{2-3}
		Property & Matrix / Shell / Core & Matrix / Shell / Core \\
		\hline
		Mass density ($\mathrm{kg/m^3}$) & $1200 / 1850 / 3900$ & $1500 / 1420 / 8900$ \\
		Specific heat ($\mathrm{J/(kg\cdot K)}$) & $1100 / 980 / 880$ & $950 / 1090 / 580$ \\
		Young's modulus ($\mathrm{GPa}$) & $3.5 / 18.0 / 350.0$ & $3.5 / 28.0 / 180.0$ \\
		Poisson's ratio & $0.35 / 0.30 / 0.22$ & $0.36 / 0.28 / 0.28$ \\
		Thermal modulus ($\mathrm{MPa/K}$) & $0.7000 / 1.1250 / 5.0000$ & $0.6875 / 1.2727 / 4.9091$ \\
		Thermal conductivity ($\mathrm{W/(m\cdot K)}$) & $0.20 / 2.50 / 30.00$ & $10.00 / 0.08 / 120.00$ \\
		Relaxation time ($\mathrm{s}$) & $0.30 / 0.10 / 0.02$ & $0.25 / 0.08 / 0.02$ \\
		Fractional order & $0.75 / 0.60 / 0.50$ & $0.75 / 0.60 / 0.50$ \\
		\hline
	\end{tabular}
\end{table}
Moreover, the sources, boundary conditions, and initial conditions in \eqref{1} over $(0,T)$ with $T=1.00\text{ s}$ are presented below with $L=1.5\times 10^{-3}\;\mathrm{m}$:
\begingroup
\allowdisplaybreaks
\setlength{\abovedisplayskip}{3pt plus 1pt minus 1pt}
\setlength{\belowdisplayskip}{3pt plus 1pt minus 1pt}
\begin{align*}
	&f_1 = f_2 = 0, \quad f_3(\boldsymbol{x},t) = -6.0\times 10^{11}\prod_{i=1}^3\Bigl[\frac{4x_i(L-x_i)}{L^2}\Bigr]^2\;\mathrm{N/m^3} \ \text{in }\Omega\times(0,T),\\[-2pt]
	& r(\boldsymbol{x},t) = 3.5\times 10^{8}\prod_{i=1}^3\frac{4x_i(L-x_i)}{L^2}\;\mathrm{W/m^3} \ \text{in }\Omega\times(0,T), \\[-2pt]
	&\boldsymbol{u}^\varepsilon(\boldsymbol{x},t) = \mathbf{0}, \quad T^\varepsilon(\boldsymbol{x},t) = 300.0\;\mathrm{K} \ \text{on }\partial\Omega\times(0,T), \\[-2pt]
	&\boldsymbol{u}^\varepsilon(\boldsymbol{x},0) = \mathbf{0}, \quad \frac{\partial\boldsymbol{u}^\varepsilon(\boldsymbol{x},0)}{\partial t} = \mathbf{0}, \quad T^\varepsilon(\boldsymbol{x},0) = 300.0\;\mathrm{K} \ \text{in }\Omega. 
\end{align*}
\endgroup

	Over $t\in[0.01, 1.00]\text{ s}$, two graded contour windows $W_1=[0.01,0.10]\text{ s}$ and $W_2=[0.10,1.00]\text{ s}$ use $\mu_0 = 6$, $\sigma = 0.50$, $\theta_{\max} = 4.89$, and $M = 25$, totaling $50$ frequencies, while DNS uses $N_t = 92$ graded time steps. With $P_2$ elements on $\mathcal{T}_{h_0}$ and $25$ MPI ranks, the detailed mesh information, computational times, and peak memory are provided in Table~\ref{tab:cost_exp12}, and the adaptive POD basis evolution and frequency solve counts are summarized in Table~\ref{tab:cost_exp2}. The simulation outcomes of the displacement $u_3$ at $t=1.00\text{ s}$ and temperature $T$ at $t=0.02\text{ s}$ in cross section $x_1 = 0.75\text{ mm}$ are illustrated in Figure~\ref{fig:exp2_fields}, and Figure~\ref{fig:exp2_errors} is plotted to visualize the evolutive relative errors over $t\in[0.01,1.00]\text{ s}$.
	
	\begin{table}[!ht]
		\footnotesize
		\caption{Summary of computational cost for Examples~1 and~2.}
		\label{tab:cost_exp12}
		\centering
		\begin{tabular}{llccc}
			\hline
			Example & Mesh & Multiscale eqs. & Cell eqs. & Homogenized eqs. \\
			\hline
			Example 1 & FEM elements & 682,500 & 5,445 & 10,368 \\
			& FEM nodes    & 114,671 & 1,092 &  2,197 \\[3pt]
			Example 2 & FEM elements & $\approx$ 135,705,600    & 5,890 & 12,000 \\
			& FEM nodes    & $\approx$ 26,772,480    & 1,162 &  3,172 \\
			\hline
			Example & Metric & DNS & HOMS & POD-HOMS \\
			\hline
			Example 1 & Computational time (s) & 589.47 & 190.94 &  72.82 \\
			& Peak memory (GiB) & --- & 101.91 & 43.77 \\[3pt]
			Example 2 & Computational time (s) & Out of memory  & 879.22 & 268.77 \\
			\hline
		\end{tabular}
	\end{table}
	
	\begin{table}[!ht]
		\footnotesize
		\caption{Adaptive POD basis evolution and frequency solve counts for Examples~1 and~2.}
		\label{tab:cost_exp2}
		\centering
		\begin{tabular}{lcc}
			\hline
			POD reduction metric & Example 1 (50 freqs) & Example 2 (100 freqs) \\
			\hline
			Initial macro anchors & 2 & 7 \\
			Initial macro basis ($r_U / r_T$) & $4 / 4$ & $13 / 14$  \\
			Enriched basis per block ($\Delta r_U / \Delta r_T$) & $0 / 4$ & $3 / 6$ \\
			Final macro basis ($r_U / r_T$) & $4 / 8$  & $16 / 20$  \\
			Macro solves (Full / Reduced) & $4 / 46$ & $13 / 87$ \\
			Cell solves (Full / Reduced) & $8 / 42$ & $8 / 92$ \\
			\hline
		\end{tabular}\\[1pt]
		{\scriptsize $r_U, r_T$: displacement and temperature basis dimensions. $\Delta r_U, \Delta r_T$: enrichment increments.}
	\end{table}
	
	\begin{figure}[!ht]
		\centering
		\includegraphics[width=1\textwidth]{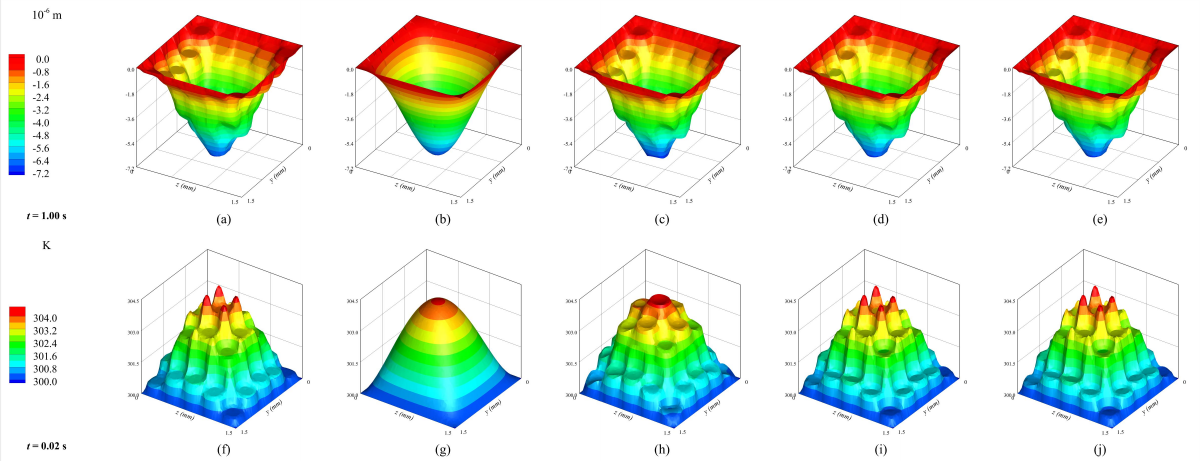}
		\setlength{\abovecaptionskip}{1pt}
		\caption{The displacement $u_3$ at $t=1.00\text{ s}$ and temperature $T$ at $t=0.02\text{ s}$ in cross section $x_1 = 0.75\text{ mm}$: (a) $u_{3,\mathrm{DNS}}^\varepsilon$, (b) $u_3^0$, (c) $u_3^{\varepsilon,1}$, (d) $u_{3,\mathrm{HOMS}}^{\varepsilon,2}$, (e) $u_{3,\mathrm{POD}}^{\varepsilon,2}$, (f) $T_{\mathrm{DNS}}^\varepsilon$, (g) $T^0$, (h) $T^{\varepsilon,1}$, (i) $T_{\mathrm{HOMS}}^{\varepsilon,2}$, (j) $T_{\mathrm{POD}}^{\varepsilon,2}$.}
		\label{fig:exp2_fields}
	\end{figure}
	
	\begin{figure}[!ht]
		\centering
		\includegraphics[width=0.8\textwidth]{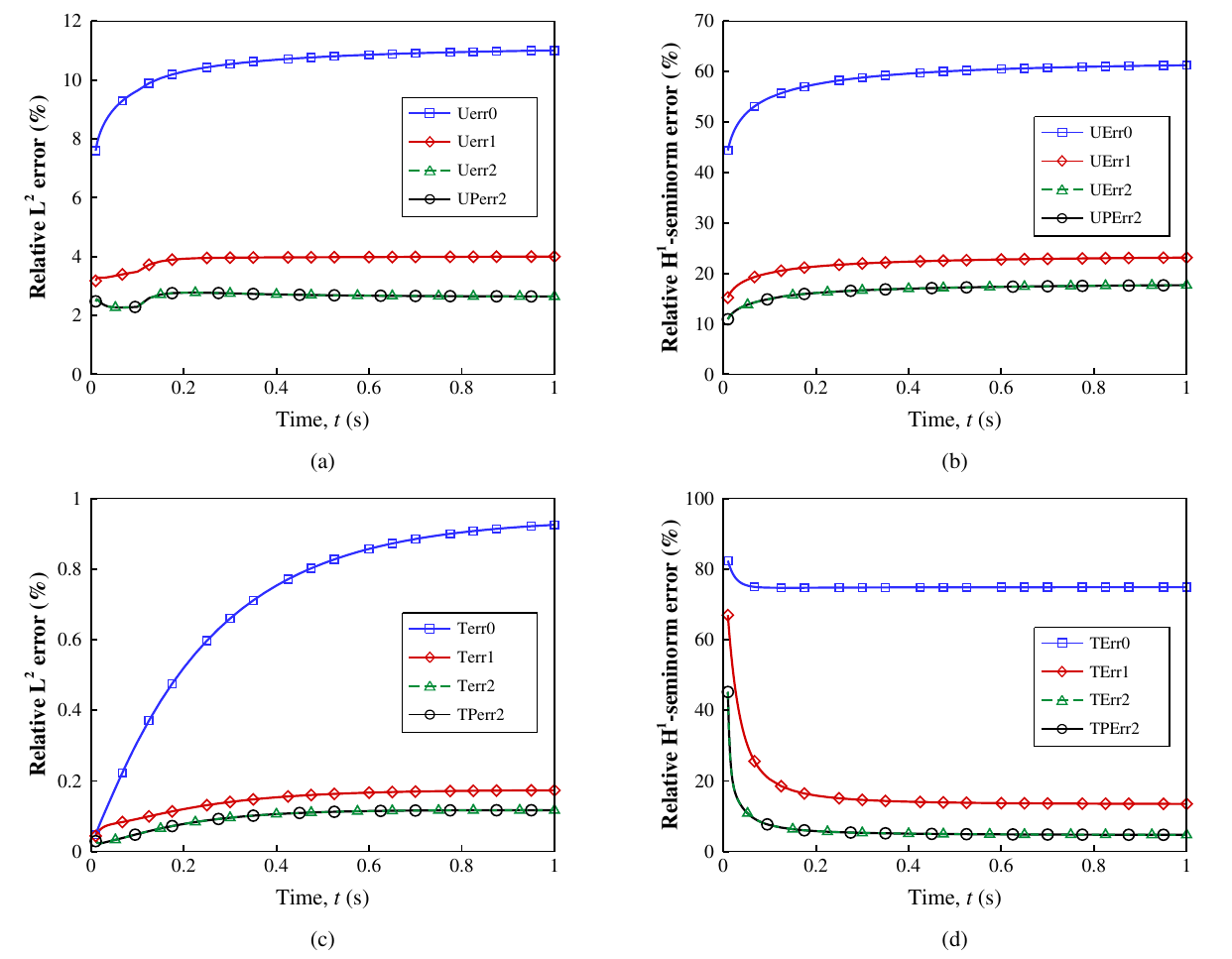}
		\setlength{\abovecaptionskip}{1pt}
		\caption{The evolutive relative errors of physical fields: (a) Uerr, (b) UErr, (c) Terr, (d) TErr.}
		\label{fig:exp2_errors}
	\end{figure}
	
	 As summarized in Table~\ref{tab:cost_exp2}, starting from $2$ initial anchors, $W_1$ performs one batch-$2$ enrichment to form a $12$-mode global basis that certifies $W_2$ without extra solves, requiring only $8/50$ full cell and $4/50$ full macroscopic solves. As illustrated in Table~\ref{tab:cost_exp12}, on $25$ MPI ranks, the POD-HOMS method cuts computational time to $72.82\text{ s}$ and lowers peak memory by $57.0\%$. From the computational results in Figures~\ref{fig:exp2_fields} and~\ref{fig:exp2_errors}, the homogenized fields capture only smooth macroscopic trends and the LOMS solution under-resolves local features, whereas the HOMS and POD-HOMS solutions closely agree and recover the  periodic core--shell oscillations of the DNS reference. Moreover, despite a disparity of six to eight orders of magnitude between the micrometer-scale displacement of order $10^{-6}\text{ m}$ and the temperature field of order $10^{2}\text{ K}$, both the HOMS and POD-HOMS methods preserve consistently low relative errors in both fields over the entire time interval, demonstrating strong computational robustness against severe cross-field scale disparities.
	
	\subsection{Example~2: Application to a large-scale composite cold-plate}\label{subsec:applications}
	Example~2 tests engineering feasibility on a 3D actively cooled dual-channel composite cold-plate for high-power electronic packaging \cite{ref:Li2026ColdPlate}. The envelope $\Omega_{\mathrm{box}} = [0,12]\times[0,12]\times[0,1.6]\text{ mm}^3$ consists of a $60\times 60\times 8$ lattice with cell size $\varepsilon = 0.20\text{ mm}$, perforated along $x_1$ by two channels over $x_2\in[2.4,4.8]\text{ mm}$ and $x_2\in[7.2,9.6]\text{ mm}$ within $x_3\in[0.4,1.2]\text{ mm}$. Each PUC embeds an ellipsoidal inclusion and a shell in a matrix. The chip-on-cold-plate packaging schematic, the whole cold-plate domain $\Omega$, and the PUC $\mathcal{Y}$ are displayed in Figure~\ref{fig:exp3_struct}. Additionally, the material parameters of the matrix, shell, and core of this composite material are detailed in Table~\ref{tab:mat_exp}. At this scale, DNS is computationally infeasible, so we compare the POD-HOMS solution directly against the HOMS solution. Notably, the HOMS method cannot be executed with $25$ MPI processes because it exceeds the maximum available memory and is therefore restricted to $6$ processes, whereas  the POD-HOMS runs smoothly with $25$ processes.
	
	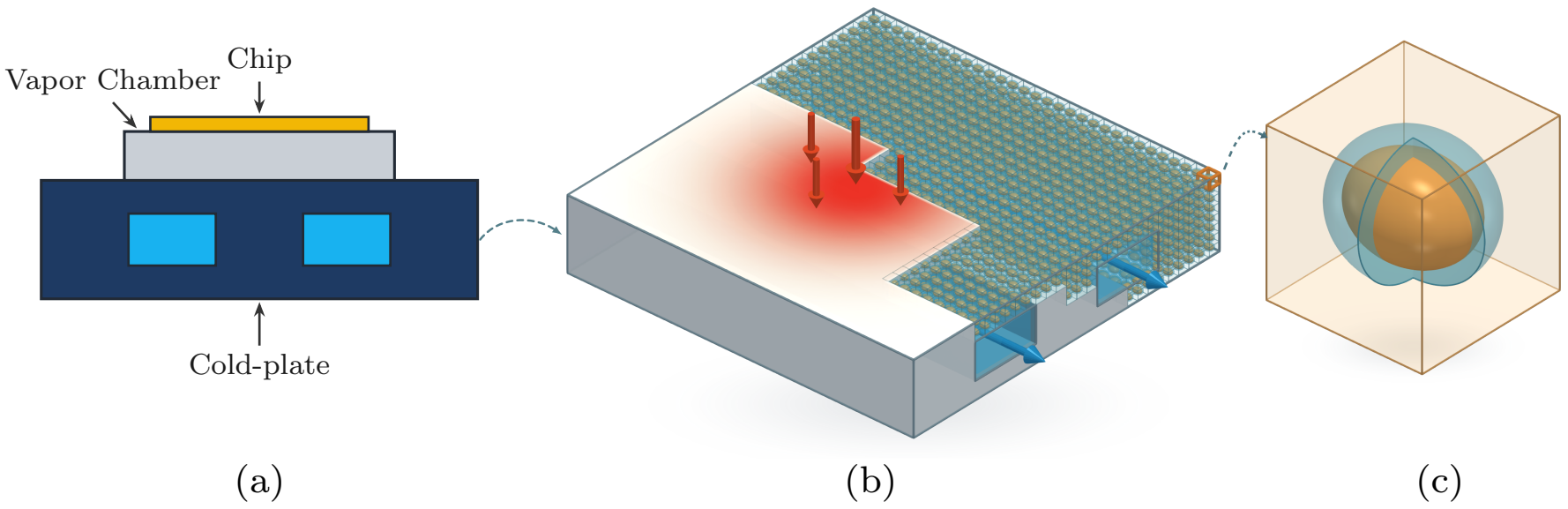
\begin{figure}[!ht]
		\centering
		\begin{tikzpicture}
			\node[inner sep=0pt] (imgA) {\includegraphics[width=0.3\textwidth]{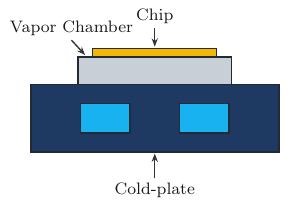}};
			\node[inner sep=0pt, anchor=west] (imgBC) at ([xshift=0.02\textwidth]imgA.east) {\includegraphics[width=0.6\textwidth,trim=140 70 175 130,clip]{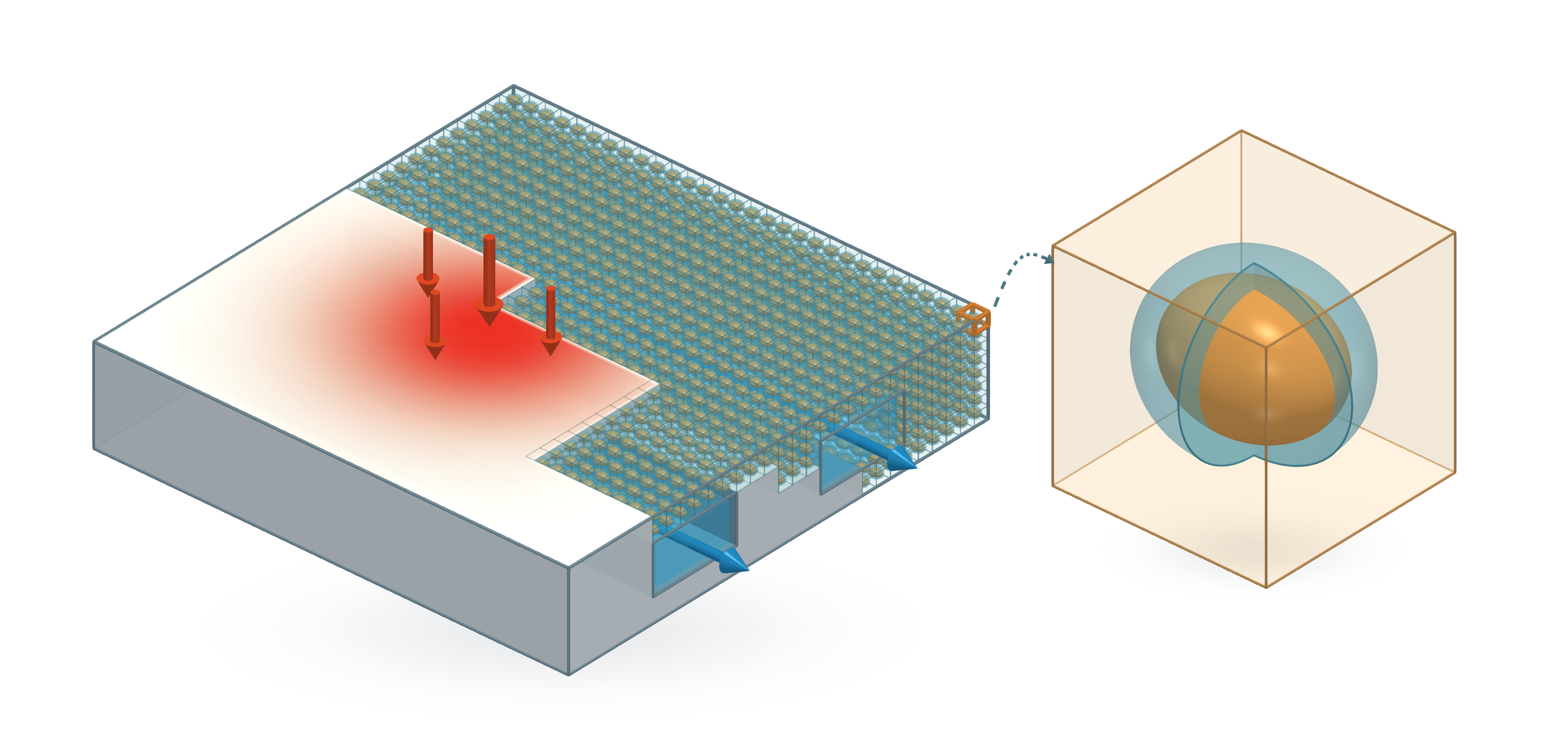}};
			\definecolor{coldPlateZoom}{HTML}{547F8A}
			\coordinate (coldPlateA) at ([xshift=-0.0165\textwidth,yshift=-0.0096\textwidth]imgA.east);
			\coordinate (coldPlateB) at ([xshift=0.011\textwidth,yshift=-0.007\textwidth]imgBC.west);
			\draw[-{Latex[length=2.2pt,width=1.65pt]},draw=coldPlateZoom,line width=0.47pt,
				line cap=round,dash pattern=on 1.25pt off 1.05pt]
				(coldPlateA) to[out=52,in=145] (coldPlateB);
			\coordinate (labelY) at ([yshift=-5pt]imgBC.south);
			\node[font=\footnotesize] at ([xshift=0.007\textwidth]imgA |- labelY) {(a)};
			\node[font=\footnotesize] at ([xshift=-0.112\textwidth]imgBC |- labelY) {(b)};
			\node[font=\footnotesize] at ([xshift=0.216\textwidth]imgBC |- labelY) {(c)};
		\end{tikzpicture}
		\setlength{\abovecaptionskip}{1pt}
		\caption{(a) Application scenario, (b) the 3D dual-channel composite cold-plate $\Omega$, (c) PUC $\mathcal{Y}$.}
		\label{fig:exp3_struct}
	\end{figure}
	
	Moreover, with zero body force and internal heat source, the top face carries a localized Gaussian heat flux and uniform clamping pressure, while all eight inner channel walls $\Gamma_{\mathrm{ch}}$ undergo convective Robin cooling to a coolant at $T_{\mathrm{cool}} = 300.0\text{ K}$:
	\begingroup
	\setlength{\abovedisplayskip}{3pt}
	\setlength{\belowdisplayskip}{3pt}
	\begin{equation*}
		\begin{aligned}
			&q_{\mathrm{top}}(x_1, x_2) = q_{\mathrm{peak}}\exp\!\left(-\frac{(x_1-x_c)^2+(x_2-y_c)^2}{2r_{\mathrm{hot}}^2}\right), \quad \sigma_{33}^\varepsilon = -2.0\;\mathrm{MPa}, \\[1pt]
			&{-}(K^\varepsilon\nabla T^\varepsilon)\cdot\boldsymbol{n} = h_{\mathrm{conv}}\bigl(T^\varepsilon - T_{\mathrm{cool}}\bigr), \quad \boldsymbol{\sigma}^\varepsilon\boldsymbol{n} = \mathbf{0} \ \text{on }\Gamma_{\mathrm{ch}},
		\end{aligned}
	\end{equation*}
	\endgroup
	where $(x_c,y_c)=(6.0,6.0)\text{ mm}$, $r_{\mathrm{hot}}=3.00\text{ mm}$, $q_{\mathrm{peak}}=2.85\times 10^5\text{ W/m}^2$, and $h_{\mathrm{conv}}=600.0\text{ W/(m}^2\cdot\text{K)}$. Lateral faces are clamped and adiabatic, the bottom face is traction-free and adiabatic, and the initial state is quiescent at $T_{\mathrm{ref}}=300.0\text{ K}$. Four contour windows span $t\in[0.001,2.00]\text{ s}$: $W_1=[0.001,0.007]\text{ s}$, $W_2=[0.007,0.05]\text{ s}$, $W_3=[0.05,0.35]\text{ s}$, and $W_4=[0.35,2.00]\text{ s}$ with $\mu_0 = 6$, $\sigma = 0.50$, $\theta_{\max} = 4.89$, and $M = 25$. The detailed mesh information, MPI ranks, and computational times are provided in Table~\ref{tab:cost_exp12}, and the adaptive POD basis evolution and frequency solve counts are summarized in Table~\ref{tab:cost_exp2}.
	
	\begin{figure}[!ht]
		\centering
		\includegraphics[width=1\textwidth]{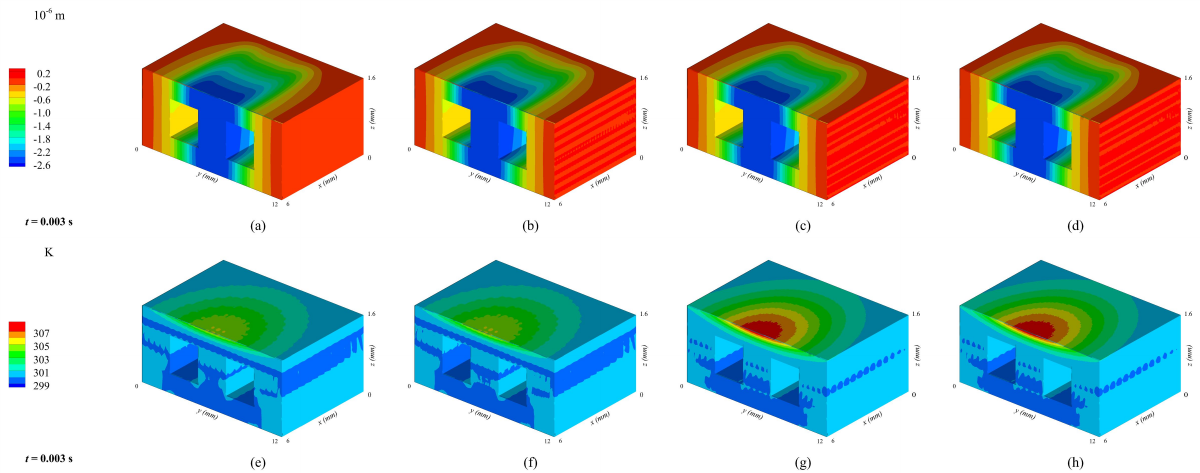}
		\setlength{\abovecaptionskip}{1pt}
		\caption{The displacement $u_3$ and temperature $T$ in the half-cutaway $x_1\le 6.0\text{ mm}$ at $t=0.003\text{ s}$: (a) $u_3^0$, (b) $u_3^{\varepsilon,1}$, (c) $u_{3,\mathrm{HOMS}}^{\varepsilon,2}$, (d) $u_{3,\mathrm{POD}}^{\varepsilon,2}$, (e) $T^0$, (f) $T^{\varepsilon,1}$, (g) $T_{\mathrm{HOMS}}^{\varepsilon,2}$, (h) $T_{\mathrm{POD}}^{\varepsilon,2}$.}
		\label{fig:exp3_fields_full}
	\end{figure}
	
	\begin{figure}[!ht]
		\centering
		\includegraphics[width=1\textwidth]{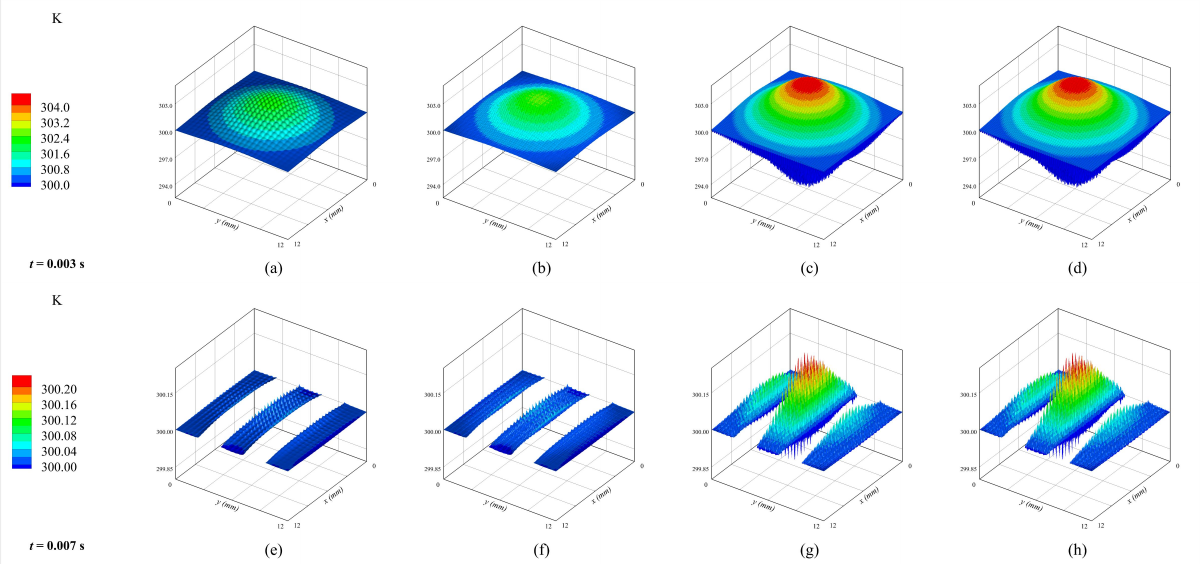}
		\setlength{\abovecaptionskip}{1pt}
		\caption{The temperature field $T$ in cross section $x_3=1.50\text{ mm}$ at $t=0.003\text{ s}$: (a) $T^0$, (b) $T^{\varepsilon,1}$, (c) $T_{\mathrm{HOMS}}^{\varepsilon,2}$, (d) $T_{\mathrm{POD}}^{\varepsilon,2}$. In cross section $x_3=0.90\text{ mm}$ at $t=0.007\text{ s}$: (e) $T^0$, (f) $T^{\varepsilon,1}$, (g) $T_{\mathrm{HOMS}}^{\varepsilon,2}$, (h) $T_{\mathrm{POD}}^{\varepsilon,2}$.}
		\label{fig:exp3_temp_slices}
	\end{figure}
	
		The half-cutaway displacement and temperature fields at $t=0.003\text{ s}$ are illustrated in Figure~\ref{fig:exp3_fields_full}, and Figure~\ref{fig:exp3_temp_slices} displays the horizontal temperature slices across the top skin and mid-channel ligaments. From the computational results in Figures~\ref{fig:exp3_fields_full} and~\ref{fig:exp3_temp_slices}, at these early instants, high-heat-capacity inclusions shielded by low-conductivity shells lag thermally behind the surrounding matrix under rapid localized heating. Both $T^0$ and $T^{\varepsilon,1}$ miss this microscale contrast, whereas $T_{\mathrm{HOMS}}^{\varepsilon,2}$ and $T_{\mathrm{POD}}^{\varepsilon,2}$ closely agree in resolving the whisker-scale spikes beneath the hotspot. As summarized in Table~\ref{tab:cost_exp2}, across $100$ frequencies, the POD-HOMS method reduces full cell and macroscopic solves to $8/100$ and $13/100$, respectively. Furthermore, as shown in Table~\ref{tab:cost_exp12}, the POD-HOMS method lowers the computational time by $69.4\%$ compared with the HOMS method.
	\endgroup
	
\section{Conclusions}\label{sec:conclusions}
In this study, a two-level POD-HOMS method is developed for the nonlocal-in-time, two-way thermo-viscoelastic coupled problem \eqref{1} in periodic composite materials. The main contributions are threefold. First, the coupled problem is transformed into the Laplace domain, where $\varepsilon$-uniform well-posedness is established on hyperbolic contours entering the left half-plane and a HOMS model with static decoupled cell problems is formulated. Second, the high-order correctors are shown to cancel the zeroth-order local balance residuals, and a global error estimate of order $\varepsilon^{1/2}$ is derived for the time-domain HOMS solution. Third, an efficient parallel two-level POD algorithm is designed, together with a unified fully discrete error bound. Numerical results show that only the high-order solutions accurately capture the microscale oscillating information and maintain strong computational robustness across coupled physical fields differing by several orders of magnitude, while the POD acceleration substantially reduces both peak memory and computational time and enables large-scale computations beyond the memory capacity of DNS and of the HOMS method. This study focuses on linear, scale-separated periodic composite materials. Future work will address stochastic and non-scale-separated composite materials and temperature-dependent nonlinearities, as well as explore neural-network-assisted multiscale solvers.
	
	\appendix
	\section{Detailed mathematical expressions of some functions}\label{app:residuals}
With $\widehat{u}_i^{\varepsilon,2}=\widehat{u}_i^0+\varepsilon\widehat{u}_i^{(1)}+\varepsilon^2\widehat{u}_i^{(2)}$ and $\widehat{\vartheta}^{\varepsilon,2}=\widehat{\vartheta}^0+\varepsilon\widehat{\vartheta}^{(1)}+\varepsilon^2\widehat{\vartheta}^{(2)}$ in \eqref{13}, the residual functions in \eqref{24} read:
	\begingroup
	\allowdisplaybreaks
	\setlength{\jot}{2pt}
	\begin{gather}
		\begin{aligned}
			\widehat{R}_{0,i}^{(0)}(\boldsymbol{x},\boldsymbol{y},\lambda)
			&= \bigl(\langle\rho\rangle - \rho\bigr)\Bigl[\lambda^2\widehat{u}_i^0 - \lambda\phi_i - \psi_i\Bigr] \\
			& + \Bigl[\widetilde{C}_{ipkl} + \widetilde{C}_{ipmn}\frac{\partial N_m^{kl}}{\partial y_n}
			+ \frac{\partial}{\partial y_j}\!\bigl(\widetilde{C}_{ijmp}N_m^{kl}\bigr) - \widetilde{C}_{ipkl}^H\Bigr]\!\frac{\partial^2\widehat{u}_k^0}{\partial x_p\partial x_l} \\
			& - \Bigl[B_{ip} + \widetilde{C}_{ipmn}\frac{\partial R_m}{\partial y_n}
			+ \frac{\partial}{\partial y_j}\!\bigl(\widetilde{C}_{ijmp}R_m + B_{ij}M^p\bigr) - B_{ip}^H\Bigr]\!\frac{\partial\widehat{\vartheta}^0}{\partial x_p},
		\end{aligned}  \\
		\widehat{R}_{0,i}^{(1)}(\boldsymbol{x},\boldsymbol{y},\lambda)
		= -\lambda^2\rho\,\widehat{u}_i^{(1)}
		- B_{ij}\frac{\partial\widehat{\vartheta}^{(1)}}{\partial x_j}
		+ \widetilde{C}_{ijmn}\frac{\partial^2\widehat{u}_m^{(1)}}{\partial x_j\partial x_n},  \\
		\begin{aligned}
			\widehat{R}_1^{(0)}(\boldsymbol{x},\boldsymbol{y},\lambda)
			&= \lambda\Bigl[\widehat{S} \!-\! \rho c \!+\! T_{\mathrm{ref}}B_{ij}\frac{\partial R_i}{\partial y_j}\Bigr]\!\widehat{\vartheta}^0
			\!+\! \lambda T_{\mathrm{ref}}\Bigl[b_{kl}^H \!-\! B_{kl} \!-\! B_{ij}\frac{\partial N_i^{kl}}{\partial y_j}\Bigr]\!\frac{\partial\widehat{u}_k^0}{\partial x_l} \\
			& + \Bigl[K_{qp} + K_{qj}\frac{\partial M^p}{\partial y_j}
			+ \frac{\partial}{\partial y_i}\!\bigl(K_{iq}M^p\bigr) - K_{qp}^H\Bigr]\!\frac{\partial^2\widehat{\vartheta}^0}{\partial x_p\partial x_q},
		\end{aligned}  \\
		\widehat{R}_1^{(1)}(\boldsymbol{x},\boldsymbol{y},\lambda)
		= -\lambda\rho c\,\widehat{\vartheta}^{(1)}
		- \lambda T_{\mathrm{ref}}B_{ij}\frac{\partial\widehat{u}_i^{(1)}}{\partial x_j}
		+ K_{ij}\frac{\partial^2\widehat{\vartheta}^{(1)}}{\partial x_i\partial x_j},  \\
		\widehat{g}_{0,i}^\varepsilon(\boldsymbol{x},\boldsymbol{y},\lambda)
		= \widehat{R}_{0,i}^{(1)}
		- \varepsilon\lambda^2\rho\,\widehat{u}_i^{(2)}
		+ \widetilde{C}_{ijmn}\frac{\partial^2\widehat{u}_m^{(2)}}{\partial x_j\partial y_n}, \label{48} \\
		\widehat{P}_{0,ij}^\varepsilon(\boldsymbol{x},\boldsymbol{y},\lambda)
		= \widetilde{C}_{ijmn}\frac{\partial\widehat{u}_m^{(2)}}{\partial x_n}
		- B_{ij}\widehat{\vartheta}^{(2)}, \\
		\begin{aligned}
			\widehat{g}_1^\varepsilon(\boldsymbol{x},\boldsymbol{y},\lambda) ={}
			\widehat{R}_1^{(1)}
			- \varepsilon\lambda\rho c\,\widehat{\vartheta}^{(2)}
			- \lambda T_{\mathrm{ref}}B_{ij}\left(\frac{\partial\widehat{u}_i^{(2)}}{\partial y_j}
			+ \varepsilon\frac{\partial\widehat{u}_i^{(2)}}{\partial x_j}\right) + K_{ij}\frac{\partial^2\widehat{\vartheta}^{(2)}}{\partial x_i\partial y_j},
		\end{aligned} \\
		\widehat{P}_{1,i}^\varepsilon(\boldsymbol{x},\boldsymbol{y},\lambda)
		= K_{ij}\frac{\partial\widehat{\vartheta}^{(2)}}{\partial x_j}. \label{49}
	\end{gather}
	\endgroup

\end{document}